\documentclass{amsart}
\usepackage{amsmath,amstext,amssymb,amsfonts,amscd,graphicx,cases}
\usepackage{mathrsfs,mathtools,amsthm}
\usepackage{xcolor,enumerate}
\newtheorem{thm}{Theorem}[section]

\newtheorem{lem}[thm]{Lemma}
\newtheorem{prop}[thm]{Proposition}
\newtheorem*{thm*}{Theorem 1.1}
\newtheorem*{lem*}{Lemma 2.1}
\theoremstyle{definition}
\newtheorem{defn}[thm]{Definition}
\theoremstyle{remark}
\newtheorem{rem}[thm]{Remark}
\numberwithin{equation}{section}

\newcommand{\lr}[1]{\langle #1 \rangle}
\newcommand{\mt}[1]{\mathfrak #1 }
\newcommand{\R}{\mathbb{R}}

\newcommand{\ellg}{\ell_{\gamma}}

\newcommand{\J}{\mathcal J}
\newcommand{\D}{\mathcal D}
\newcommand{\Sspace}{\mathcal S}
\newcommand{\E}{\mathcal E}
\newcommand{\Qp}{Q^+}
\newcommand{\Qm}{Q^-}
\newcommand{\norm}[1]{\left\|#1\right\|}
\DeclareMathOperator{\HM}{HM}

\title[Boltzmann equation with soft potentials]
{Well-posedness and scattering for the cutoff Boltzmann equation
with soft potentials in $\mathbb{R}^3$}

\author{Chih-Yu Chou}
\address{Department of Mathematics, National Tsing Hua University, Hsinchu, Taiwan 30013, R.O.C.}
\email{rubycychou@gmail.com}

\author{Ling-Bing He}
\address{Department of Mathematical Sciences, Tsinghua University, Beijing 100084, P.R. China}
\email{hlb@tsinghua.edu.cn}

\author{Jin-Cheng Jiang}
\address{Department of Mathematics, National Tsing Hua University, Hsinchu, Taiwan 30013, R.O.C., and National Center for Theoretical Sciences, National Taiwan University, Taipei, Taiwan, R.O.C.}
\email{jcjiang@math.nthu.edu.tw}

\author{Daniel E. Spector}
\address{Department of Mathematics, National Taiwan Normal University, Taipei 106308, Taiwan, R.O.C.}
\email{spectda@gapps.ntnu.edu.tw}

\begin{document}

\begin{abstract}
We establish global well-posedness and scattering for the cutoff Boltzmann equation in $\mathbb{R}^3$ with soft potentials $-2<\gamma<-1$. 
This extends the range of kinetic exponents covered by the Strichartz-based small-data global theory from \([-1,1]\) to \((-2,1]\).
Writing $\gamma=-1-s$, we assume that the nonnegative initial datum is small in the directional Bessel potential norm $\|\mathcal J_0^\kappa f_0\|_{L^a_{x,v}}$, where $0<s<\kappa<1$, $a=6/(2-s+\kappa)$, and $\mathcal J_0^\kappa$ differentiates in the direction $\nabla_v+\nabla_x$. We also require $f_0\in L^{a_2}_{x,v}$ for a suitable auxiliary exponent, without smallness in this norm. The full solution is obtained in Lebesgue and Strichartz spaces; persistence of directional Sobolev regularity is not asserted.

For the  range $-3<\gamma<-1$, we further establish local well-posedness for arbitrarily large nonnegative data subject to two Lebesgue integrability conditions, with principal exponent $6/(3+\gamma)$ and no derivative or velocity-weight assumptions. The lifespan depends only on the principal norm. We correct angular and Strichartz exponent conditions in the earlier local theory of the second and third authors and recover the entire nonendpoint principal Strichartz range. Both results assume a bounded nonnegative angular kernel. The proofs combine kinetic Strichartz estimates, convolution estimates for the gain operator, and the Kaniel--Shinbrot iteration.
\end{abstract}

\maketitle

\section{Introduction and main results}

We study the global well-posedness of the Cauchy problem for the
cutoff Boltzmann equation with small initial data for $-2<\gamma<-1$, as well as local well-posedness for large initial data for $-3<\gamma<-1$,
\begin{equation}\label{Boltzmann-eq}
\left\{
\begin{aligned}
&{\partial_t f}+v\cdot\nabla_x f =Q(f,f),\\
&f(0,x,v)=f_0(x,v) \geq 0,
\end{aligned}
\right.
\end{equation}
in $(0,\infty)\times\mathbb{R}^3\times\mathbb{R}^3$
where the collision operator $Q(f,f)$ is given by 
\[
Q(f,f)(v)=\int_{\mathbb{R}^3}\int_{\omega\in S^{2}_+}(f'f'_{*}-ff_{*}) B(v-v_{*},\omega)\; d\omega dv_{*},
\]
and $d\omega$ is the solid-angle element on the hemisphere $S^2_+=\{\omega\in S^2:(v-v_*)\cdot\omega\geq0\}$, determined by the relative velocity.
We use the abbreviations $f'=f(x,v',t)\;,\;f'_{*}=f(x,v'_{*},t)\;,\;f_{*}=f(x,v_{*},t)$, 
and the relation between the pre- and post-collisional velocities is given by
\[
v'=v-[\omega\cdot(v-v_{*})]\omega\;,\;v'_{*}=v_{*}+[\omega\cdot(v-v_{*})]\omega\;,\;\omega\in S^{2}_+.
\]

The collision kernel $B$ is the product of a kinetic factor and an angular factor,
\begin{equation}\label{D:kernel}
B(v-v_*,\omega)=|v-v_*|^{\gamma}\;b(\cos\theta) ,
\end{equation}
where 
\[
-3<\gamma \leq 1\;,\;\cos\theta=\lr{\omega,(v-v_*)/|v-v_*|}\;,0\leq\theta\leq \pi/2.
\]
Writing $z=\cos\theta$, we recall the integrable form of Grad's cutoff assumption for the nonnegative angular function $b$
\begin{equation}\label{D:Grad}
\int_{S^{2}_+} b(\cos\theta)d\omega<\infty.
\end{equation}
For the main results we impose the stronger assumption $b(z)\in L^\infty([0,1])$; see Remark~\ref{angular-cutoff-rem}.
The cases $-3<\gamma<0,\;\gamma=0,\;0<\gamma<1$ and $\gamma=1$ correspond to soft potentials,
Maxwell molecules, hard potentials, and hard spheres, respectively. When the cutoff condition~\eqref{D:Grad}
is satisfied, the collision operator $Q$ can be split into the gain term $Q^{+}$ and the loss term $Q^{-}$.    
It is useful to introduce the bilinear gain and loss terms
\begin{equation}\label{gain-loss-def}
\begin{split}
 Q^+(f,g)(v)=\int_{{\R}^3}\int_{S^{2}_+}  f(v')g(v_*') B(v-v_*,\omega)
d\omega dv_*, \\
 Q^{-}(f,g)(v)=\int_{{\R}^3}\int_{S^{2}_+}  f(v)g(v_*) B(v-v_*,\omega)
d\omega dv_*.
\end{split}
\end{equation}

We first give a brief overview of the development of well-posedness results for the small-data Cauchy problem
for the cutoff Boltzmann equation.
Illner and Shinbrot~\cite{IS84} first established global existence of solutions to~\eqref{Boltzmann-eq}
for several cutoff models when the initial data exhibit exponential decay in the spatial variable and satisfy suitable velocity-weight assumptions. The so-called Kaniel--Shinbrot iteration method
used in~\cite{IS84} originated in the earlier work~\cite{KS78}. Different cutoff models were subsequently studied extensively
during that decade using the same iteration or fixed-point arguments; see~\cite{BPT88, G96}
and the references therein for more details. These results rely on exponential decay assumptions on the initial data in the spatial or velocity variables.

Castella and Perthame~\cite{CP96} proved the Strichartz estimates for the kinetic equation in the 1990s. However, these estimates were used much later to relax the exponential decay assumptions imposed on the initial data for the Boltzmann equation, because of the complicated structure of the collision operator, as we shall see below.
Ars\'{e}nio~\cite{Ars11} adopted a collision kernel whose kinetic factor belongs to $L^p$ and applied Strichartz estimates to prove the existence of global weak solutions, without establishing uniqueness, under the smallness condition $\| f_0\|_{L^D_{x,v}}\leq\varepsilon$, where $D=2,3$ is the dimension of each of the spatial and velocity variables. The main obstruction to obtaining strong solutions seems to come from the asymmetry of the loss term.

In~\cite{HJ17}, the second and third authors identified the case $\gamma=2-D$ as scaling-critical and proved global existence, uniqueness, and scattering of mild solutions to the gain-only Boltzmann equation with $\| f_0\|_{L^D_{x,v}}\leq\varepsilon$ using Strichartz estimates~\cite{Ovc11}. In the case $D=2$, Chen et al.~\cite{CDP21} used bilinear spacetime estimates to study the gain-only Boltzmann equation with $\| f_0\|_{L^2_{x,v}}\leq\varepsilon$.
Under the additional assumption $\|\lr{v}^{\frac{1}{2}+}\lr{\nabla_x}^{\frac{1}{2}+} f_0\|_{L^2_{x,v}}<\infty$, they proved global existence, uniqueness, and scattering of nonnegative mild solutions to the full equation. The last condition is used to overcome the asymmetry of the loss term when applying the Kaniel--Shinbrot iteration. Inspired by~\cite{CDP21}, the second and third authors in~\cite{HJ23} used Strichartz estimates and convolution inequalities for the soft-potential gain operator established by Alonso et al.~\cite{ACG10} to establish analogous well-posedness and scattering results for the case $D=3,\;-1\leq\gamma<0$, under the conditions $\|\lr{v}^{\ellg} f_0(x,v)\|_{L^3_{x,v}}\leq\varepsilon$ and $\|\lr{v}^{\ellg} f_0\|_{L^{15/8}_{x,v}}<\infty$, with $\ellg=0$ when $\gamma=-1$ and $1+\gamma<\ellg<3/2$ when $-1<\gamma<0$. Here the velocity weight compensates for the scaling, and no regularity assumption is required. 
For $b(z)=z$, He, Jiang, Kuo and Liang~\cite{HJ24} studied the gain operator for Maxwell molecules, hard potentials and hard spheres, $0\leq\gamma\leq1$. A key feature of their gain estimates is that they do not require an increase in the velocity moment in passing from the inputs to the output, as is also the case for the soft-potential estimates in~\cite{ACG10}. They applied these estimates to the weighted small-data Cauchy problem.

To place the remaining range $-3<\gamma<-1$ in context, we first recall that the interplay between velocity weights and spatial regularity in determining the well/ill-posedness of the Boltzmann equation in $L^2_{x,v}$-based spaces was studied by Chen and Holmer~\cite{Chen24} and subsequently by Chen et al. in~\cite{CSZ24,CSZ23, CGSZ26}.
Hu et al.~\cite{Zhou26} also extended the application of the div--curl lemma from the study of wave equations to the small-data Cauchy problem in $L^p$-based spaces for the cutoff Boltzmann equation in the range $-2<\gamma\leq1$. Their assumptions involve the weight $\lr{x-(t+1)v}^l$ and spatial Besov regularity of order $2/p$. For $p>1$, the range is $\frac{3}{p}-2<\gamma<\frac{2}{p}-1$, and $p=1$ corresponds to $\gamma=1$. Their main theorem establishes global well-posedness rather than scattering.

An advantage of the Strichartz-space approach is that, in the range $-1\leq\gamma\leq1$, it requires suitable velocity weights but no spatial regularity. As we shall see, for global existence in the range $-2<\gamma<-1$ our argument uses directional regularity in place of a velocity-weight assumption. In particular, the initial norm involves $\nabla_v+\nabla_x$, not separate Sobolev norms in the two variables. This distinction reflects the different analytic properties of the collision operator in these regimes.
The local theorem stated in~\cite[Theorem~1.2]{HJ23} uses $6/(3+\gamma)$ as the principal data exponent and an auxiliary Lebesgue integrability condition. Our global theorem instead uses the lower exponent $a=6/(3+\gamma+\kappa)$ together with directional regularity and an auxiliary integrability assumption. This is because the proof of the local theorem allows greater flexibility in the choice of time exponents. For local existence throughout $-3<\gamma<-1$, the present paper corrects the earlier argument while retaining its principal data exponent. 

For the global result with $-2<\gamma<-1$, the scaling suggests applying fractional velocity derivatives to the collision operator. However, the well-known commutator identity
\[
[\partial_{v_j},\partial_t+v\cdot\nabla_x]=\partial_{x_j},\qquad 1\leq j\leq D,
\]
shows that velocity differentiation does not commute with the free transport operator. We denote the Fourier transform by
\begin{equation}\label{Fourier}
\widehat h(\xi,\eta)=\int e^{-i(x\cdot\xi+v\cdot\eta)}h (x,v)\,dx\,dv.
\end{equation}
Let $U(t)f_0(x,v)=f_0(x-tv,v)$ and $0<s<1$. This motivates the introduction of the transported fractional derivative $D^s_{v+tx}$, defined by the Fourier multiplier identity
\begin{equation}\label{mixed-derivative}
\widehat{D_{v+tx}^s \;g}(\xi, \eta) = \vert{}\eta + t\xi\vert{}^s \;\widehat{g}(\xi, \eta).
\end{equation}
Note that  $\widehat{U(t-\tau)g}(\xi,\eta)=\widehat g(\xi,\eta+(t-\tau)\xi)$. The key observation is that  
\[
D_{v+tx}^s \circ U(t-\tau)\; g(x,v) = U(t-\tau) \circ D_{v+\tau x}^s\; g(x,v),
\]
since both have the Fourier transform $|\eta+t\xi|^s \widehat g(\xi,\eta+(t-\tau)\xi)$.
Nevertheless, the vanishing spatial coefficient in $\nabla_v+t\nabla_x$ as $t\downarrow0$ prevents the required uniform estimates, as demonstrated by Proposition~\ref{ce-prop}.

To overcome this difficulty, we introduce the directional Bessel potential operator $\J_t^\kappa$, defined in~\eqref{J}, with Fourier symbol $(1+|\eta+(1+t)\xi|^2)^{\kappa/2}$. This operator preserves the required transport commutation identity while avoiding the degeneracy at $t=0$. The resulting time-decay factor plays a crucial role in our nonlinear estimates.

The present global strategy, however, breaks down at $\gamma=-2$ because the time-weight constant in~\eqref{bilinear} diverges (see Remark~\ref{blowup}). New ideas are therefore needed for global existence and scattering in the very soft potential range $-3<\gamma\leq-2$. The local result below does cover this range.

To state our main results, let us introduce the mixed Lebesgue norm
\[
\|f(t,x,v)\|_{L^q_tL^r_xL^p_v}
\] where the notation  $L^q_tL^r_xL^p_v$ stands for the space $L^q([0,\infty);L^r
(\mathbb{R}^3;L^p(\mathbb{R}^3)))$. We use $L^a_{x,v}$ to denote $L_x^a(\mathbb{R}^3;L_v^a(\mathbb{R}^3))$. 
The subscript $v$ in $L_v^p$ specifies the variable of integration. This notation should not be confused with weighted $L^p$ norms used in the literature.

We now introduce the solution spaces for the global theorem.
Given $\gamma$ satisfying $-2<\gamma<-1$, we write $\gamma=-1-s$, where $0<s<1$.
Choose $\kappa$ so that
\begin{equation}\label{sk}
 0<s<\kappa<1.
\end{equation}
The following global exponents are chosen in terms of $s$ and $\kappa$. 

Choose $\rho$ in the open interval
\begin{equation}\label{rhointerval}
 \max\left\{\frac{2-s+\kappa}{9},\frac{2-s+3\kappa}{12}\right\}
 <\rho<
 \min\left\{\frac{2-s+\kappa}{6},\frac{5-s+4\kappa}{18}\right\},
\end{equation}
and choose $a_2$ so that
\begin{equation}\label{a2interval}
 \frac{4-2s+\kappa}{6}-\frac\rho2
 <\frac1{a_2}<1-\frac{3\rho-\kappa}{2}.
\end{equation}
Both parameter intervals are nonempty, as shown in Lemma~\ref{admissible}, where the admissibility of the following triples is also established.

Following~\eqref{rhointerval}~\eqref{a2interval}, we define the admissible triples $(q,r,p)$ and
$(\widetilde{q},\widetilde{r},\widetilde{p})$ for the Strichartz spaces as follows (see Section~2):
\begin{equation}\label{mainexponents}
 \frac1q=\frac{2-s+\kappa}{2}-3\rho,\quad
 \frac1r=\rho,\quad
 \frac1p=\frac{2-s+\kappa}{3}-\rho,\quad
 \frac1a=\frac{1}{2}(\frac{1}{p}+\frac{1}{r}),
\end{equation}
and 
\begin{equation}\label{dualmain}
 \frac1{\widetilde q}=6\rho-\frac{2-s+3\kappa}{2},\quad
 \frac1{\widetilde r'}=2\rho-\frac\kappa3,\quad
 \frac1{\widetilde p'}=\frac{2-s+2\kappa}{3}-2\rho.
\end{equation}
where primes denote H\"older conjugates. These two admissible triples are sufficient to study the gain-only Boltzmann equation.

To study the full equation, we define the auxiliary admissible triple $(q_2,r_2,p_2)$ and the exponent $R$:
\begin{gather}
\frac1{q_2}=\frac{3\rho-\kappa}{2}, \quad
  \frac1{p_2}=\frac1{a_2}+\frac\rho2-\frac\kappa6,\quad
 \frac1{r_2}=\frac1{a_2}-\frac\rho2+\frac\kappa6, \label{auxexponents} \\
 \frac1R=\rho-\frac\kappa3. \label{auxq}
\end{gather}

Using the Fourier transform defined in~\eqref{Fourier}, we define the directional Bessel potential
\begin{equation}\label{J}
\J_t^\kappa=\left(1-\sum_j (\partial_{v_j}+(1+t)\partial_{x_j} )^2\right)^{\kappa/2},
\end{equation}
whose Fourier symbol is $(1+|\eta+(1+t)\xi|^2)^{\kappa/2}$. 
In particular, the initial  Bessel potential $\J_0^\kappa$  has  symbol 
$(1+|\eta+\xi|^2)^{\kappa/2}$.

For the global theorem, a mild solution of~\eqref{Boltzmann-eq}
with initial datum $f_0$ on a time interval $I=[0,T]$ or $I=[0,\infty)$
is understood to satisfy, for every $t\in I$,
\[
 U(-t)f(t)=f_0+\int_0^t U(-\tau)Q(f,f)(\tau)\,d\tau
 \qquad\text{in }L^{a_2}_{x,v},
\]
where the integral is understood along characteristics as in Lemma~\ref{profiles};
that is, it agrees almost everywhere with
$\int_0^t Q(f,f)(\tau,x+\tau v,v)\,d\tau$.

Our first main result is the following.
\begin{thm}\label{main}
Assume $b(z)\in L^{\infty}([0,1]),\;b\geq 0$ in~\eqref{D:kernel}.  
 Write $\gamma=-1-s$, where $0<s<1$, and choose $\kappa$ satisfying $s<\kappa<1$. Let the exponents
$a,\;a_2,(q,r,p),\;(q,R,p)$, and $(q_2,r_2,p_2)$ be defined as in~\eqref{sk}--\eqref{auxq}.
There exists $\varepsilon>0$, depending only on the fixed exponent tuple and collision kernel, such that the following assertion holds. Assume $f_0\geq 0$,
\begin{equation}\label{data}
 \|\J_0^\kappa f_0\|_{L^a_{x,v}}\le\varepsilon,
 \qquad M:=\|f_0\|_{L^{a_2}_{x,v}}<\infty.
\end{equation}
Then \eqref{Boltzmann-eq} has a global nonnegative mild solution satisfying
\begin{equation}\label{bounds}
\begin{split}
 &\|f\|_{L_t^qL_x^rL_v^p}+\| (1+t)^{\kappa} f\|_{L_t^qL_x^RL_v^p}+\|f\|_{L_t^\infty L^a_{x,v}}\le C\varepsilon, \\
 & \|f\|_{L_t^\infty([0,\infty);L^{a_2}_{x,v})}+\|f\|_{L_t^{q_2}L_x^{r_2}L_v^{p_2}}\le CM.
\end{split}
\end{equation}
In particular,
\[
 f\in C([0,\infty);L^a_{x,v}\cap L^{a_2}_{x,v})\cap L_t^qL_x^rL_v^p.
\]
The solution is unique among all global nonnegative mild solutions with the
same initial datum and finite $\D$ and $\E_2$ norms, defined
in~\eqref{D} and~\eqref{E}, respectively; see Section~\ref{uniqueness-section}.
Moreover, the solution scatters in both $L^a_{x,v}$ and $L^{a_2}_{x,v}$, i.e., there exists $f_\infty\in L^a_{x,v}\cap L^{a_2}_{x,v}$ such that
\begin{equation}\label{scattering}
 \|U(-t)f(t)-f_\infty\|_{L^a_{x,v}}
 +\|U(-t)f(t)-f_\infty\|_{L^{a_2}_{x,v}}\longrightarrow0\qquad\text{as }t\to\infty.
\end{equation}
For two initial data $f_0, \;\widetilde f_0$ in the small ball with solutions $f,\;\widetilde f$, we have 
\begin{equation}\label{lip}
 \|f-\widetilde f\|_{L_t^\infty([0,\infty);L^{a_2}_{x,v})}+\|f-\widetilde f\|_{L_t^{q_2}L_x^{r_2}L_v^{p_2}}\le 
 C\|f_0-\widetilde f_0\|_{L^{a_2}_{x,v}}.
\end{equation}
The solution map is also continuous into $L_t^\infty L^a_{x,v}$ for the data norm
$\|\J_0^\kappa f_0\|_{L^a_{x,v}}+\|f_0\|_{L^{a_2}_{x,v}}$. The smallness threshold and all constants depend only on the fixed exponents and the collision kernel, and are independent of $M$ in~\eqref{data}.
\end{thm}

\begin{rem}
Persistence of directional Sobolev regularity for the full solution is not asserted.
\end{rem}
\begin{rem}
The assumption $b\in L^\infty([0,1])$, $b\geq0$, is a bounded form of Grad's angular cutoff and is stronger than the integrable cutoff condition~\eqref{D:Grad}. The reason for imposing this stronger assumption is that the convolution estimates for the gain operator 
require additional angular integrability, as is apparent from Section~5 of~\cite{ACG10} and the counterexamples in Remark~\ref{angular-cutoff-rem}. This integrability does not follow from
~\eqref{D:Grad} alone.  For the exponents in Theorem~\ref{main}, it suffices to assume
\[
 \int_0^1 b(z)\bigl(z^{-\nu}+(1-z^2)^{-\nu/2}\bigr)\,dz<\infty,
 \qquad 3\rho-\kappa<\nu<1,
\]
where $z=\cos\theta$. This condition follows from the boundedness of $b$; see Remark~\ref{angular-cutoff-rem} for details. The local theorem uses different exponents, for which the corresponding sufficient angular condition is verified in Section~\ref{local-proof}.
\end{rem}

We next state a local result over the full range $-3<\gamma<-1$. It uses the gain-only method of~\cite{HJ17} and the comparison argument of~\cite{HJ23}, with corrected angular assumptions  and admissible triples. Unlike Theorem~\ref{main}, it requires only Lebesgue integrability of the initial data, at a different principal exponent. The precise corrections to the earlier local results are 
discussed in Section~\ref{loc3:sec:corrections}.

For the local theorem and its proof in Section~\ref{local-proof}, set
\begin{equation}\label{loc3:eq:parameters}
 k=3+\gamma\in(0,2).
\end{equation}
The following notation is used only for the local theorem and Section~\ref{local-proof}; in particular, $\alpha$ is the local principal-triple parameter, and $m_*,(q_\ell,r_\ell,p_\ell)$ replace the global auxiliary exponents. Define
\begin{equation}\label{loc3:eq:dataexp}
 a_s=\frac6{k},\qquad \frac{24}{7k}\leq m_*<\frac4k.
\end{equation}
Thus $k/4<1/m_*\leq7k/24$. For any $1/2<\alpha<2/3$, define the principal triple
\begin{equation}\label{loc3:eq:main}
 \frac1{p_s}=\frac{\alpha k}{3},\qquad \frac1{r_s}=d=\frac{(1-\alpha)k}{3},
 \qquad \frac1{q_s}=\frac{(2\alpha-1)k}{2}.
\end{equation}
Set
\begin{equation}\label{loc3:eq:work}
 \alpha_c=\max\{\alpha,5/8\},\qquad d_c=\frac{(1-\alpha_c)k}{3},
\end{equation}
and denote by $(q_c,r_c,p_c)$ the principal triple with $\alpha$ replaced by $\alpha_c$.
For the auxiliary triple choose
\begin{equation}\label{loc3:eq:aux-gap}
 \max\left\{0,\frac{2k}{3}-\frac{2}{m_*},2d-\frac23\left(1-\frac1{m_*}\right)\right\}<\chi<\frac{2}{3m_*}.
\end{equation}
This interval is nonempty, as proved in Section~\ref{loc3:sec:aux-exp}. Set
\begin{equation}\label{loc3:eq:aux}
 \frac1{p_{\ell}}=\frac1{m_*}+\frac{\chi}{2},\qquad \frac1{r_{\ell}}=\frac1{m_*}-\frac{\chi}{2},
 \qquad \frac1{q_{\ell}}=\frac32\chi.
\end{equation}
Write $I_T=[0,T]$. A mild solution in the class below satisfies, for every $t\in I_T$,
\begin{equation}\label{loc3:eq:mild}
 U(-t)f(t)=f_0+\int_0^t U(-\tau)Q(f,f)(\tau)\,d\tau
 \quad\text{in }L^{m_*}_{x,v},
\end{equation}
where the integral is understood along characteristics, i.e. as the almost-everywhere integral of $Q(f,f)(\tau,x+\tau v,v)$. The two collision terms separately have finite characteristic integrals in the class below.

\begin{thm}[Local well-posedness for $-3<\gamma<-1$]\label{main-local}
Assume $-3<\gamma<-1$ and $0\leq b\in L^\infty([0,1])$. Let the exponents be defined by \eqref{loc3:eq:dataexp}--\eqref{loc3:eq:aux}. For every nonnegative initial datum $f_0\in L^{a_s}_{x,v}\cap L^{m_*}_{x,v}$, there exists $T>0$ and a nonnegative mild solution of \eqref{Boltzmann-eq} such that
\begin{equation}\label{loc3:eq:class}
 \begin{split}
 f\in {}&C(I_T;L^{a_s}_{x,v}\cap L^{m_*}_{x,v})\\
 &\cap L^{q_s}(I_T;L^{r_s}_xL^{p_s}_v)
 \cap L^{q_{\ell}}(I_T;L^{r_{\ell}}_xL^{p_{\ell}}_v).
 \end{split}
\end{equation}
If $M_s=\norm{f_0}_{L^{a_s}_{x,v}}>0$, one may take
\begin{equation}\label{loc3:eq:life}
 T=(c/M_s)^{2/(-1-\gamma)}.
\end{equation}
If $M_s=0$, the zero solution is global. The solution obeys
\begin{align}
 \norm{f}_{L^\infty(I_T;L^{a_s}_{x,v})}+\norm{f}_{L^{q_s}(I_T;L^{r_s}_xL^{p_s}_v)}&\leq C M_s,\label{loc3:eq:bound1}\\
 \norm{f}_{L^\infty(I_T;L^{m_*}_{x,v})}+\norm{f}_{L^{q_{\ell}}(I_T;L^{r_{\ell}}_xL^{p_{\ell}}_v)}&\leq C\norm{f_0}_{L^{m_*}_{x,v}}.\label{loc3:eq:bound2}
\end{align}
It is unique among nonnegative mild solutions belonging to
\[
 L^{q_s}(I_T;L^{r_s}_xL^{p_s}_v)\cap L^\infty(I_T;L^{m_*}_{x,v})
 \cap L^{q_{\ell}}(I_T;L^{r_{\ell}}_xL^{p_{\ell}}_v).
\]
For two data with principal norms bounded by $M_0>0$, their constructed solutions on the common interval $T=(c/M_0)^{2/(-1-\gamma)}$ satisfy
\begin{equation}\label{loc3:eq:lip}
 \begin{split}
 &\norm{f-\widetilde f}_{L^\infty(I_T;L^{m_*}_{x,v})}
 +\norm{f-\widetilde f}_{L^{q_{\ell}}(I_T;L^{r_{\ell}}_xL^{p_{\ell}}_v)}\\
 &\qquad\leq C\norm{f_0-\widetilde f_0}_{L^{m_*}_{x,v}}.
 \end{split}
\end{equation}
The solution map is continuous from the intersection data space with its sum norm into $C(I_T;L^{a_s}_{x,v})\cap L^{q_s}(I_T;L^{r_s}_xL^{p_s}_v)$. The constants $c,C$ depend only on the fixed exponents and collision kernel, not on the auxiliary data norm. In particular, the principal triple may range over the entire open nonendpoint interval $1/2<\alpha<2/3$.
\end{thm}

\begin{rem}[Original auxiliary data assumption]
 If the data satisfy the assumption of Theorem 1.2 in \cite{HJ23}, namely $f_0\in L^{a_s}\cap L^{m_{\rm HJ}}$ with $1/m_{\rm HJ}=(5\alpha-1)k/6$, choose
 \[
 \frac1{m_*}=\min\left\{\frac{7k}{24},\frac{(5\alpha-1)k}{6}\right\}.
 \]
 Then $k/4<1/m_*\leq7k/24$ and $m_{\rm HJ}\leq m_*<a_s$. Lebesgue interpolation gives $f_0\in L^{m_*}$. Thus no strengthening of the original data assumption is necessary (with the corrected angular assumption). 
\end{rem}

The remainder of this paper is organized as follows. In Section~2, we review the Strichartz estimates for the kinetic transport equation and establish the necessary bounds. Section~3 constructs the global gain-only upper solution. Section~4 solves the full equation globally, verifies the properties of the solution, and gives an example illustrating the difficulties caused by the degeneracy of symbols. Section~\ref{local-proof} proves the local theorem and identifies the corrections to the earlier local results.

\section{Strichartz spaces and related estimates}

\subsection{Classical Strichartz inequalities}
We recall the Strichartz estimates for the kinetic transport equation,
\begin{equation}\label{E:KT}
\left\{
\begin{aligned}
&\partial_t u(t,x,v)+v\cdot\nabla_x u(t,x,v) =F(t,x,v),\;\;(t,x,v)\in (0,\infty)\times\mathbb{R}^D\times\mathbb{R}^D,\\
& u(0,x,v)=u_0(x,v).
\end{aligned}
\right.
\end{equation}
To state the Strichartz estimates for~\eqref{E:KT},  we need the following definition.
\begin{defn}\label{D:admissible}
An exponent triple $(q,r,p)$ with $1\leq p,q,r\leq\infty$ is called KT-admissible if
\begin{equation}\label{admis-scale}
\frac{1}{q}=\frac{D}{2}{\Big ( \frac{1}{p}-\frac{1}{r} }{\Big )}
\end{equation}
\begin{equation}\label{pr-star-2}
1\leq a\leq\infty,\;\;p^*(a)\leq p\leq a, \;\;a\leq r\leq r^*(a)
\end{equation}
except in the case $D=1,\;(q,r,p)=(a,\infty,a/2)$. Here $a=\HM(p,r)$ denotes the harmonic mean of $p$ and $r$, namely
\begin{equation}\label{har-scale}
\frac{1}{a}=\frac{1}{2}{\Big ( \frac{1}{p}+\frac{1}{r} }{\Big )}
\end{equation}
Furthermore, the sharp lower bound $p^*(a)$ for $p$ and upper bound $r^*(a)$ for $r$ are
\begin{equation}\label{pr-star-1}
\left\{
\begin{array}{lll}
p^*(a)=\frac{Da}{D+1}, & r^*(a)=\frac{Da}{D-1} & {\rm if}\;\frac{D+1}{D}\leq a\leq\infty, \\
p^*(a)=1, & r^*(a)=\frac{a}{2-a} & {\rm if}\; 1\leq a\leq \frac{D+1}{D}.
\end{array}
\right.
\end{equation}
\end{defn}
\begin{rem}
The triples of the form $(q,r,p)=(a,r^*(a),p^*(a))$ for 
$\frac{D+1}{D}\leq a<\infty$ are called endpoint triples.  
Bennett, Bez, Guti\'{e}rrez, and Lee~\cite{BBGL14} proved that the endpoint Strichartz estimate fails in all dimensions.
\end{rem}

The mild solution of the kinetic equation~\eqref{E:KT} can be written as 
\begin{equation}\label{integal-equation}
u=U(t)u_0+W(t)F
\end{equation}
where 
\begin{equation}\label{D:solution-maps}
U(t)u_0=u_0(x-vt,v)\;,\; W(t)F=\int_0^{t} U(t-s)F(s)ds.
\end{equation}
The mixed-norm estimates for $U(t)$ and $W(t)$ are called homogeneous and inhomogeneous Strichartz estimates, respectively. We record the Strichartz estimates for~\eqref{integal-equation} in the following proposition.
\begin{prop}[\cite{Ovc11}]\label{Strichartz-est} 
Let $u$ satisfy~\eqref{E:KT}.  The estimate
\begingroup
\large
\begin{equation}\label{E:Strichartz}
\|u\|_{L^q_tL^r_xL^p_v}\leq C( \|u_0\|_{L^a_{x,v}} +\|F\|_{L^{\tilde{q}'}_tL^{\tilde{r}'}_xL^{\tilde{p}'}_v}  )
\end{equation}
\endgroup
holds if both $(q,r,p)$ and $(\tilde q,\tilde r,\tilde p)$
are nonendpoint KT-admissible triples and
$a=\HM(p,r)=\HM(\tilde p',\tilde r')$ with $1<a<\infty$.
Here primes denote H\"older conjugates.
\end{prop}

\subsection{Parameter intervals and admissibility conditions}
\begin{lem}\label{admissible}
We use the notation introduced in~\eqref{sk}-\eqref{auxq}. The intervals \eqref{rhointerval} and \eqref{a2interval} are nonempty.    
All exponents below are in $(1,\infty)$, and
\[
 (q,r,p),\quad(\widetilde q,\widetilde r,\widetilde p),\quad
 (q_2,r_2,p_2),\quad(q_2,p_2',r_2')
\]
are nonendpoint KT-admissible triples. Their harmonic means are $a,a',a_2,a_2'$, respectively.
\end{lem}
\begin{proof}
Let the two lower endpoints in \eqref{rhointerval} be $L_1,L_2$ and the two upper endpoints $U_1,U_2$, in the displayed order. Direct subtraction gives
\[
 U_1-L_1>0,\quad U_2-L_1=\frac{1+s+2\kappa}{18}>0,
\]
\[
 U_1-L_2=\frac{2-s-\kappa}{12}>0,\qquad
 U_2-L_2=\frac{4+s-\kappa}{36}>0.
\]
Thus the $\rho$ interval \eqref{rhointerval}  is nonempty. Also
\begin{equation}\label{rholower}
 \rho>\frac{2-s+3\kappa}{12}>
 \frac{1+\kappa}{6}>\frac\kappa3,
\end{equation}
where the middle and last inequalities use $\kappa>s$ and $\kappa<1$.

Since $2-s+\kappa<3$, the bound $\rho<U_1$ implies $0<\rho<1/2$, $0<1/p<1$, and $1/q>0$. The inequality $\rho>L_1$ is precisely $1/q<1/a$. The scaling and harmonic mean identities follow from \eqref{mainexponents}. Thus $(q,r,p)$ is 
nonendpoint KT-admissible.

Since
\[
 \frac1{\widetilde q}=6(\rho-L_2),\qquad
 \frac1{a'}-\frac1{\widetilde q}=6(U_2-\rho),
\]
we have $0<1/\widetilde q<1/a'$. The reciprocals $1/\widetilde r'$ and $1/\widetilde p'$ in \eqref{dualmain} lie in $(0,1)$ by \eqref{rhointerval} and \eqref{rholower}. Moreover,
\[
 \frac1{\widetilde r'}+\frac1{\widetilde p'}=\frac2a,\qquad
 \frac1{\widetilde q}=\frac32\left(\frac1{\widetilde r'}-\frac1{\widetilde p'}\right).
\]
Hence the dual $(\widetilde q,\widetilde r,\widetilde p)$ is nonendpoint KT-admissible and has harmonic mean $a'$.

By~\eqref{rholower}, $\rho-\kappa/3>0$. Let $L_*,U_*$ be the lower and upper endpoints in~\eqref{a2interval}. 
They satisfy
\[
 L_*=\frac1p+\frac{\rho}{2}-\frac{\kappa}{6},\qquad U_*=1-\frac{3\rho-\kappa}{2},\qquad
 L_*-\frac{3\rho-\kappa}{2}=\frac1{\widetilde p'}>0.
\]
Furthermore,
\[
 U_*-L_*=\frac{1+s+\kappa}{3}-\rho
 >\frac{1+7s+2\kappa}{18}>0,
\]
using $\rho<U_2$. Thus the $a_2$ interval \eqref{a2interval} is nonempty. Since $a_2^{-1}>L_*$ and $a_2^{-1}<U_*$,
\[
 0<\frac1{r_2}=\frac{1}{a_2}-\frac{\rho}{2}+\frac{\kappa}{6}<\frac1{p_2}=\frac{1}{a_2}+\frac{\rho}{2}-\frac{\kappa}{6}<1.
\]
Also $1/q_2=(3\rho-\kappa)/2<a_2^{-1}$ and $1/q_2<1-a_2^{-1}$, so $q_2>a_2$ and $q_2>a_2'$. The scaling identity follows from 
$1/p_2-1/r_2=\rho-\kappa/3$, and the harmonic-mean identities and dual scaling relation follow immediately. This proves all assertions.
\end{proof}

\subsection{Bilinear estimates}
The following convolution estimate is closely related to Theorem~2 of Alonso, Carneiro and Gamba~\cite{ACG10}. Since the angular integrability condition plays an essential role in our subsequent analysis, we give a self-contained proof for three-dimensional elastic collisions, based on explicit collision marginals and interpolation at a fixed collision angle.
\begin{prop}[cf.~\cite{ACG10}]\label{P:Convolution}
 Let $D=3$, $1<\mt{p},\mt{q},\mt{r}<\infty$, and $-3<\gamma<0$, with
 \begin{equation}\label{gainvelocity}
 1/\mt{p}+1/\mt{q}=1+\gamma/3+1/\mt{r}.
 \end{equation}
Assume that the collision kernel is given by~\eqref{D:kernel}, with $b\geq0$, and that, for some
\begin{equation}\label{angular-exponent}
 \nu>3\max\left\{0,\frac1{\mt{p}}-\frac1{\mt{r}},
                      \frac1{\mt{q}}-\frac1{\mt{r}}\right\},
\end{equation}
we have
\begin{equation}\label{angular-integrability}
 \mathcal B_\nu:=\int_0^1 b(z)\bigl(z^{-\nu}+(1-z^2)^{-\nu/2}\bigr)\,dz<\infty.
\end{equation}
Then $Q^+$ is a bounded bilinear map from $L^{\mt{p}}(\R^3)\times L^{\mt{q}}(\R^3)$ into $L^{\mt{r}}(\R^3)$ and satisfies the estimate
\begin{equation}\label{velocitygain}
\|Q^{+}(f,g)\|_{L^{\mt{r}}_v(\R^3)}\leq C\mathcal B_\nu\|f\|_{L^{\mt{p}}_v(\R^3)}\|g\|_{L^{\mt{q}}_v(\R^3)},
\end{equation}
where $C$ depends only on the exponents, $\gamma$ and $\nu$.
\end{prop}

\begin{proof}
We give a direct proof based on the Hardy--Littlewood--Sobolev (HLS)
inequality and explicit collision marginals. Unlike an argument using
dyadic angular intervals, we work at a fixed value of $z$ and integrate
in $z$ only after interpolation.

\medskip
\noindent\textbf{Step 1. The weak form and angular disintegration.}
By positivity it suffices initially to take $f,g,\phi\ge0$, with
$\phi$ a dual test function. The collision transformation
\[
 (v,v_*,\omega)\longmapsto(v',v_*',-\omega)
\]
is an involution of the collision domain, preserves $|v-v_*|$ and $z$,
and has absolute Jacobian one. 
Consequently,
\begin{equation}\tag{\ref{velocitygain}a}\label{prop25:weak}
 \int_{\R^3} Q^+(f,g)(v)\phi(v)\,dv
 =\int f(v)g(v_*)\phi(v')\,d\Lambda,
\end{equation}
where
\[
 d\Lambda=|v-v_*|^\gamma b(z)\,dv\,dv_*\,d\omega
\]
on the collision domain.

Write $v-v_*=\ell\sigma$, where $\ell>0$, $\sigma\in\mathbb{S}^2$.
At fixed $\sigma$ and $0<z<1$, write
\begin{equation}\tag{\ref{velocitygain}b}\label{prop25:angular-coordinates}
 \omega=z\sigma+\sqrt{1-z^2}\,\eta,\qquad
 \eta\in\mathbb{S}^1_\sigma:=\{\eta\in\mathbb{S}^2:\eta\cdot\sigma=0\}.
\end{equation}
If $d\eta$ denotes arc length on $\mathbb{S}^1_\sigma$, then
$d\omega=dz\,d\eta$ and $\int_{\mathbb{S}^1_\sigma}d\eta=2\pi$.
Define a measure $d\mu_z$ on the variables
$(v,\ell,\sigma,\eta)$ by
\[
 d\mu_z=dv\,\ell^{2+\gamma}\,d\ell\,d\sigma\,d\eta .
\]
In these variables
\begin{equation}\tag{\ref{velocitygain}c}\label{prop25:velocities}
 v_*=v-\ell\sigma,\qquad v'=v-\ell z\omega.
\end{equation}
For nonnegative measurable $F,G,H$ put
\[
 T_z(F,G,H)=\int F(v)G(v_*)H(v')\,d\mu_z.
\]
Tonelli's theorem and \eqref{prop25:weak} give the exact identity
\begin{equation}\tag{\ref{velocitygain}d}\label{prop25:disintegration}
 \int_{\R^3}Q^+(f,g)(v)\phi(v)\,dv
 =\int_0^1 b(z)T_z(f,g,\phi)\,dz.
\end{equation}
The endpoints $z=0,1$ are irrelevant to the Lebesgue integral.

\medskip
\noindent\textbf{Step 2. Marginal identities.}
For any nonnegative measurable function $\Phi$ on
$\R^3\times\R^3$, define
\[
 I(\Phi)=\int_{\R^3}\int_{\R^3}
 \Phi(a,c)|a-c|^\gamma\,dc\,da.
\]
We shall prove the following three identities for each $0<z<1$:
\begin{align}
 \int\Phi(v,v_*)\,d\mu_z
 &=2\pi I(\Phi),\tag{\ref{velocitygain}e}\label{prop25:marginal12}\\
 \int\Phi(v,v')\,d\mu_z
 &=2\pi z^{-(3+\gamma)}I(\Phi),\tag{\ref{velocitygain}f}\label{prop25:marginal13}\\
 \int\Phi(v_*,v')\,d\mu_z
 &=2\pi (1-z^2)^{-(3+\gamma)/2}I(\Phi).
 \tag{\ref{velocitygain}g}\label{prop25:marginal23}
\end{align}

\emph{First marginal.}
Integrating in $\eta$ and then using polar coordinates gives
\begin{align*}
 \int\Phi(v,v_*)\,d\mu_z
 &=2\pi\int_{\R^3}\int_0^\infty\int_{\mathbb{S}^2}
   \Phi(v,v-\ell\sigma)\ell^{2+\gamma}
     \,d\sigma\,d\ell\,dv\\
 &=2\pi\int_{\R^3}\int_{\R^3}
   \Phi(v,w)|v-w|^\gamma\,dw\,dv.
\end{align*}
This proves \eqref{prop25:marginal12}.

\emph{Angular averaging identity.}
Let $\mathcal F=\{(\sigma,\eta):\sigma\in\mathbb{S}^2,\
\eta\in\mathbb{S}^1_\sigma\}$, equipped with the measure
$d\sigma\,d\eta$. It is invariant under simultaneous rotations
$(\sigma,\eta)\mapsto(O\sigma,O\eta)$, $O\in SO(3)$.
For constants $c_1,c_2$ with $c_1^2+c_2^2=1$, the map
\[
 (\sigma,\eta)\longmapsto n=c_1\sigma+c_2\eta
\]
takes values in $\mathbb{S}^2$ and commutes with rotations. Its pushforward
measure is therefore a rotation-invariant finite measure on $\mathbb{S}^2$.
Such a measure is a constant multiple of surface measure. Its total
mass is $(4\pi)(2\pi)=8\pi^2$, so the constant is $2\pi$.
Equivalently, for any nonnegative measurable $\psi$,
\begin{equation}\tag{\ref{velocitygain}h}\label{prop25:uniform}
 \int_{\mathbb{S}^2}\int_{\mathbb{S}^1_\sigma}
 \psi(c_1\sigma+c_2\eta)\,d\eta\,d\sigma
 =2\pi\int_{\mathbb{S}^2}\psi(n)\,dn.
\end{equation}
This identity justifies explicitly the angular changes of variables
in the two remaining marginal formulas.

\emph{Second marginal.}
Since $v-v'=\ell z\omega$, apply \eqref{prop25:uniform} with
$(c_1,c_2)=(z,\sqrt{1-z^2})$. We find
\begin{align*}
 \int\Phi(v,v')\,d\mu_z
 &=2\pi\int_{\R^3}\int_0^\infty\int_{\mathbb{S}^2}
   \Phi(v,v-\ell z n)\ell^{2+\gamma}\,dn\,d\ell\,dv\\
 &=2\pi z^{-(3+\gamma)}
   \int_{\R^3}\int_0^\infty\int_{\mathbb{S}^2}
   \Phi(v,v-Rn)R^{2+\gamma}\,dn\,dR\,dv\\
 &=2\pi z^{-(3+\gamma)} I(\Phi).
\end{align*}
Here $R=\ell z$, so
$\ell^{2+\gamma}d\ell=z^{-(3+\gamma)}R^{2+\gamma}dR$.
This proves \eqref{prop25:marginal13}.

\emph{Third marginal.}
First change $v$ to $v_*=a=v-\ell\sigma$ for fixed
$(\ell,\sigma,\eta)$; this translation has Jacobian one.
Writing $s_z=\sqrt{1-z^2}$, we have
\begin{align*}
 v'-v_*&=\ell(\sigma-z\omega)\\
 &=\ell s_z(s_z\sigma-z\eta).
\end{align*}
Because $s_z^2+z^2=1$, we can apply \eqref{prop25:uniform} again,
now with $(c_1,c_2)=(s_z,-z)$. Thus
\begin{align*}
 \int\Phi(v_*,v')\,d\mu_z
 &=2\pi\int_{\R^3}\int_0^\infty\int_{\mathbb{S}^2}
   \Phi(a,a+\ell s_z n)\ell^{2+\gamma}\,dn\,d\ell\,da\\
 &=2\pi s_z^{-(3+\gamma)}
   \int_{\R^3}\int_0^\infty\int_{\mathbb{S}^2}
   \Phi(a,a+Rn)R^{2+\gamma}\,dn\,dR\,da\\
 &=2\pi (1-z^2)^{-(3+\gamma)/2}I(\Phi).
\end{align*}
In the second line we used $R=\ell s_z$.
This proves \eqref{prop25:marginal23}.

In particular, if $d\Lambda_J=\mathbf1_J(z)d\Lambda$ for a measurable
angular interval $J\subset(0,1)$, integration in $z$ yields exactly
the angularly localized marginal formulas:
\begin{align*}
 \int\Phi(v,v_*)\,d\Lambda_J&=M_J I(\Phi),\\
 \int\Phi(v,v')\,d\Lambda_J&=M_J^{(1)}I(\Phi),\\
 \int\Phi(v_*,v')\,d\Lambda_J&=M_J^{(2)}I(\Phi),
\end{align*}
where
\begin{align*}
 M_J&=2\pi\int_J b(z)\,dz,\\
 M_J^{(1)}&=2\pi\int_J b(z)z^{-(3+\gamma)}\,dz,\\
 M_J^{(2)}&=2\pi\int_J b(z)(1-z^2)^{-(3+\gamma)/2}\,dz.
\end{align*}
One may first take $J$ compactly contained in $(0,1)$ and then
pass to general intervals by monotone convergence.

\medskip
\noindent\textbf{Step 3. The three pairwise HLS estimates.}
Set
\[
 A=1+\gamma/3\in(0,1),\qquad
 X=1/\mt{p},\quad Y=1/\mt{q},\quad K=1/\mt{r}',
\]
where $\mt{r}'$ is the H\"older conjugate of $\mt{r}$.
By \eqref{gainvelocity},
\begin{equation}\tag{\ref{velocitygain}i}\label{prop25:sum}
 X+Y+K=1+A,\qquad X,Y,K\in(0,1).
\end{equation}
The classical HLS inequality for the kernel $|a-c|^\gamma$
asserts that for $a_1,a_2\in(A,1)$ and $a_1+a_2=1+A$,
\[
 \iint F_1(a)F_2(c)|a-c|^\gamma\,dc\,da
 \le C_{a_1,a_2,\gamma}
 \norm{F_1}_{L^{1/a_1}}\norm{F_2}_{L^{1/a_2}}.
\]
Applying this to \eqref{prop25:marginal12}--\eqref{prop25:marginal23},
respectively, gives the three inequalities
\begin{align}
 T_z(F,G,H)&\le C
 \norm{F}_{L^{1/a_1}}\norm{G}_{L^{1/a_2}}\norm{H}_{L^\infty},
 \tag{\ref{velocitygain}j}\label{prop25:pair12}\\
 T_z(F,G,H)&\le C z^{-3A}
 \norm{F}_{L^{1/a_1}}\norm{G}_{L^\infty}\norm{H}_{L^{1/a_2}},
 \tag{\ref{velocitygain}k}\label{prop25:pair13}\\
 T_z(F,G,H)&\le C s_z^{-3A}
 \norm{F}_{L^\infty}\norm{G}_{L^{1/a_1}}\norm{H}_{L^{1/a_2}}.
 \tag{\ref{velocitygain}l}\label{prop25:pair23}
\end{align}
Here $3A=3+\gamma$, and constants are independent of $z$.
The reciprocal exponent vectors of these estimates are
$(a_1,a_2,0)$, $(a_1,0,a_2)$, and $(0,a_1,a_2)$.

\medskip
\noindent\textbf{Step 4. Explicit interpolation in the three reciprocals.}
We record the interpolation argument rather than appeal to an
abstract interpolation theorem. Suppose a positive trilinear integral
$T_z$ satisfies estimates at reciprocal vectors
\[
 e^{(i)}=(e^{(i)}_1,e^{(i)}_2,e^{(i)}_3)
 \quad (1\le i\le m)
\]
with constants $C_i(z)$, and let
\[
 e=(X,Y,K)=\sum_{i=1}^m\lambda_i e^{(i)},\qquad
 \lambda_i\ge0,\quad \sum_i\lambda_i=1.
\]
Discard terms with $\lambda_i=0$. Set $F_1=F$, $F_2=G$, $F_3=H$.
Since $e_j>0$, define $F_{ij}=F_j^{e^{(i)}_j/e_j}$, interpreting
the zero power as the constant function one. Then
$\prod_i F_{ij}^{\lambda_i}=F_j$ pointwise. H\"older's inequality
on the common measure space $d\mu_z$ gives
\begin{align*}
 T_z(F,G,H)
 &\le \prod_i T_z(F_{i1},F_{i2},F_{i3})^{\lambda_i}\\
 &\le \prod_i C_i(z)^{\lambda_i}
       \prod_{j=1}^3\prod_i
          \norm{F_j^{e^{(i)}_j/e_j}}_{L^{1/e^{(i)}_j}}^{\lambda_i}\\
 &= \prod_i C_i(z)^{\lambda_i}
       \norm{F}_{L^{1/X}}\norm{G}_{L^{1/Y}}\norm{H}_{L^{1/K}}.
\end{align*}
In the last equality we used
\[
 \norm{F_j^{e^{(i)}_j/e_j}}_{L^{1/e^{(i)}_j}}
 =\norm{F_j}_{L^{1/e_j}}^{e^{(i)}_j/e_j}
\]
for $e^{(i)}_j>0$, and the $L^\infty$ norm of one otherwise.
Consequently, the constants in the estimates are log-convex in
the reciprocal vectors.

\medskip
\noindent\textbf{Step 5. Control near $z=0$.}
Write
\[
 \mathcal N=\norm{F}_{L^{1/X}}\norm{G}_{L^{1/Y}}\norm{H}_{L^{1/K}}.
\]
For $0<z\le1/2$, one has $s_z\ge\sqrt3/2$. Thus
\eqref{prop25:pair12} and \eqref{prop25:pair23} have uniformly bounded constants;
only \eqref{prop25:pair13} has a singular constant $Cz^{-3A}$.

First suppose $Y>A$. Put $S=1+A-Y\in(A,1)$ and
$\lambda=X/S\in(0,1)$. By \eqref{prop25:sum},
\[
 (X,Y,K)=\lambda(S,Y,0)+(1-\lambda)(0,Y,S).
\]
Both vectors correspond to nonsingular estimates
\eqref{prop25:pair12} and \eqref{prop25:pair23}. Hence
\begin{equation}\tag{\ref{velocitygain}m}\label{prop25:boundY}
 T_z(F,G,H)\le C\mathcal N.
\end{equation}

Now suppose $Y\le A$. Choose a small $\varepsilon>0$ and set
\[
 Y_0=A+\varepsilon<1,\qquad
 S_0=1+A-Y_0,\qquad t=1-\frac{Y}{Y_0}\in(0,1).
\]
The following explicit three-vector convex combination is useful:
\begin{align}
 (X,Y,K)
 &=t(X_1,0,1+A-X_1)\notag\\
 &\quad+(1-t)\lambda(S_0,Y_0,0)
       +(1-t)(1-\lambda)(0,Y_0,S_0),\tag{\ref{velocitygain}n}\label{prop25:combo}
\end{align}
where
\begin{equation}\tag{\ref{velocitygain}o}\label{prop25:coefficients}
 \lambda=\frac{X-tA}{t(1-A)+(1-t)S_0},\qquad
 X_1=A+\lambda(1-A).
\end{equation}
To verify that the coefficients are admissible, observe that as
$\varepsilon\downarrow0$,
\[
 tA\longrightarrow A-Y,\qquad
 t+(1-t)S_0\longrightarrow1.
\]
Since $K<1$, equation \eqref{prop25:sum} implies $X>A-Y$, and
$X<1$. Therefore for all sufficiently small $\varepsilon>0$,
\[
 tA<X<t+(1-t)S_0,
\]
which is exactly $0<\lambda<1$ in \eqref{prop25:coefficients}.
In particular $A<X_1<1$ and $A<Y_0,S_0<1$.
The first coordinate in \eqref{prop25:combo} equals
$tA+\lambda[t(1-A)+(1-t)S_0]=X$; the second equals
$(1-t)Y_0=Y$; the third is $K$ by \eqref{prop25:sum}.
Thus \eqref{prop25:combo} holds, with every pairwise HLS exponent
strictly inside its admissible range.

Apply Step 4 to \eqref{prop25:combo}, using the singular pair
\eqref{prop25:pair13} only for the first vector and the two nonsingular
pairs for the other vectors. We obtain
\[
 T_z(F,G,H)
 \le (C_1 z^{-3A})^{t}
       C_2^{(1-t)\lambda}
       C_3^{(1-t)(1-\lambda)}\mathcal N
 \le C z^{-3At}\mathcal N .
\]
Moreover
\[
 3At=3A\left(1-\frac{Y}{A+\varepsilon}\right)
 \longrightarrow 3(A-Y)=3\left(X-\frac1{\mt{r}}\right)
 \quad\text{as }\varepsilon\downarrow0.
\]
The strict inequality \eqref{angular-exponent} allows us to
fix a sufficiently small positive $\varepsilon$ so that
$3At<\nu$. Together with \eqref{prop25:boundY}, this gives
\begin{equation}\tag{\ref{velocitygain}p}\label{prop25:near0}
 T_z(F,G,H)\le C z^{-\nu}\mathcal N
 \qquad (0<z\le1/2).
\end{equation}
The strictness is important: no uniform bound on the HLS constants
as $\varepsilon\downarrow0$ is needed.

\medskip
\noindent\textbf{Step 6. Control near $z=1$ and in the interior.}
For $s_z\le1/2$ the only singular pair is \eqref{prop25:pair23},
with factor $s_z^{-3A}$. Interchanging the first and second
coordinates in the preceding convex combinations interchanges
\eqref{prop25:pair13} and \eqref{prop25:pair23}, and leaves
\eqref{prop25:pair12} nonsingular. This is an interchange of the exponent
coordinates and the estimates, not an assumption that $Q^+$ is
symmetric. The resulting critical power is
\[
 3(A-X)_+=3\left(Y-\frac1{\mt{r}}\right)_+,
 \qquad a_+:=\max\{a,0\}.
\]
Using \eqref{angular-exponent} again, we deduce
\begin{equation}\tag{\ref{velocitygain}q}\label{prop25:near1}
 T_z(F,G,H)\le C s_z^{-\nu}\mathcal N
 \qquad(s_z\le1/2).
\end{equation}

On the remaining region, $z\ge1/2$ and $s_z\ge1/2$,
all three pairwise estimates have bounded constants.
The same convex combinations show
\begin{equation}\tag{\ref{velocitygain}r}\label{prop25:middle}
 T_z(F,G,H)\le C\mathcal N.
\end{equation}
Combining \eqref{prop25:near0}--\eqref{prop25:middle}, we have for all $0<z<1$,
\begin{equation}\tag{\ref{velocitygain}s}\label{prop25:fixedz}
 T_z(F,G,H)
 \le C\bigl(z^{-\nu}+(1-z^2)^{-\nu/2}\bigr)
       \norm{F}_{L^{\mt{p}}}\norm{G}_{L^{\mt{q}}}\norm{H}_{L^{\mt{r}'}}.
\end{equation}

\medskip
\noindent\textbf{Step 7. Integration against the angular kernel.}
By \eqref{prop25:disintegration} and \eqref{prop25:fixedz},
\begin{align*}
 \int_{\R^3}Q^+(f,g)(v)\phi(v)\,dv
 &\le C\int_0^1 b(z)
       \bigl(z^{-\nu}+(1-z^2)^{-\nu/2}\bigr)\,dz\\
 &\qquad\times
       \norm{f}_{L^{\mt{p}}}\norm{g}_{L^{\mt{q}}}
       \norm{\phi}_{L^{\mt{r}'}}\\
 &=C\mathcal B_\nu
       \norm{f}_{L^{\mt{p}}}\norm{g}_{L^{\mt{q}}}
       \norm{\phi}_{L^{\mt{r}'}} .
\end{align*}
By $L^{\mt{r}}$ duality, this proves \eqref{velocitygain} for
nonnegative functions. The argument is justified throughout by
Tonelli's theorem for nonnegative integrands, or by monotone
approximation from bounded compactly supported functions.
For general real or complex inputs, use
$|Q^+(f,g)|\le Q^+(|f|,|g|)$; the gain integral is absolutely
convergent almost everywhere by the bound for the nonnegative
majorant. This completes the proof.
\end{proof}

\begin{rem}\label{angular-cutoff-rem}
The integrable cutoff~\eqref{D:Grad}, which in three dimensions is equivalent to $\int_0^1 b(z)\,dz<\infty$, does not in general suffice for~\eqref{velocitygain}. In particular, the constants in the proof of Theorem~2 of~\cite{ACG10} (see (5.2) and (5.14) there) contain singular angular weights that need not be integrable under~\eqref{D:Grad}. The conditions~\eqref{angular-exponent}--\eqref{angular-integrability} provide a sufficient replacement.

To see that the issue is not merely a limitation of the proof, suppose $1/\mt{p}>1/\mt{r}$ and choose $0<\beta<3(1/\mt{p}-1/\mt{r})$. Take $b(z)=z^{-1+\beta}$, $f_\varepsilon=\mathbf1_{\{|v|\leq\varepsilon\}}$ and $g=\mathbf1_{\{1/2\leq|v|\leq3\}}$. For $|v|\leq\varepsilon/4$, restricting the collision integral to $1\leq|v_*|\leq2$ and $0<z\leq\varepsilon/4$ gives $|v'|\leq\varepsilon$, $1/2\leq|v_*'|\leq3$ and $|v-v_*|\simeq1$ for small $\varepsilon$. Consequently, $Q^+(f_\varepsilon,g)(v)\gtrsim\varepsilon^\beta$, and
\[
 \frac{\|Q^+(f_\varepsilon,g)\|_{L^{\mt{r}}}}
 {\|f_\varepsilon\|_{L^{\mt{p}}}\|g\|_{L^{\mt{q}}}}
 \gtrsim\varepsilon^{\beta-3(1/\mt{p}-1/\mt{r})}\longrightarrow\infty
 \quad\text{as }\varepsilon\downarrow0,
\]
although $b\in L^1([0,1])$.

Similarly, if $1/\mt{q}>1/\mt{r}$, choose $0<\beta<3(1/\mt{q}-1/\mt{r})$ and take
\[
 b(z)=(1-z^2)^{-1+\beta/2},\qquad
 f=\mathbf1_{\{1/2\leq|v|\leq3\}},\qquad
 g_\varepsilon=\mathbf1_{\{|v|\leq\varepsilon\}}.
\]
For $|v|\leq\varepsilon/4$, restrict to $1\leq|v_*|\leq2$ and
$0<\sqrt{1-z^2}\leq\varepsilon/4$. The collision formulas give
$|v_*'-v|=|v'-v_*|=|v-v_*|\sqrt{1-z^2}$.
Hence $|v_*'|\leq\varepsilon$, $1/2\leq|v'|\leq3$ and
$|v-v_*|\simeq1$ for small $\varepsilon$. The angular mass of this region is
\[
 \int_{\sqrt{1-\varepsilon^2/16}}^1
       (1-z^2)^{-1+\beta/2}\,dz
 =\int_0^{\varepsilon/4}\frac{w^{\beta-1}}{\sqrt{1-w^2}}\,dw
 \simeq\varepsilon^\beta,
\]
where $w=\sqrt{1-z^2}$. Consequently, $Q^+(f,g_\varepsilon)(v)\gtrsim\varepsilon^\beta$ on $|v|\leq\varepsilon/4$, and
\[
 \frac{\|Q^+(f,g_\varepsilon)\|_{L^{\mt{r}}}}
 {\|f\|_{L^{\mt{p}}}\|g_\varepsilon\|_{L^{\mt{q}}}}
 \gtrsim\varepsilon^{\beta-3(1/\mt{q}-1/\mt{r})}\longrightarrow\infty
 \quad\text{as }\varepsilon\downarrow0,
\]
again with $b\in L^1([0,1])$. These two examples exhibit the distinct singular angular endpoints $z=0$ and $z=1$.

For Theorem~\ref{main}, only the exponent triples $(\mt{p},\mt{q},\mt{r})=(p,p,\widetilde p')$, $(p,p_2,r_2)$ and $(p_2,p,r_2)$ are needed. From~\eqref{mainexponents}, \eqref{dualmain} and~\eqref{auxexponents},
\[
 \frac1p-\frac1{\widetilde p'}=\frac1{p_2}-\frac1{r_2}
 =\rho-\frac\kappa3>0,
 \qquad \frac1p-\frac1{r_2}<0,
\]
where the last inequality follows from~\eqref{a2interval}. Hence the right-hand side of~\eqref{angular-exponent} equals $3\rho-\kappa$ in all three cases. By~\eqref{rhointerval} and~\eqref{sk},
\[
 0<3\rho-\kappa<\frac{2-s-\kappa}{2}<1.
\]
In particular, we may take $\nu=(2-s-\kappa)/2$. For $b\in L^\infty([0,1])$ and $0<\nu<1$,
\[
 \mathcal B_\nu\leq\|b\|_{L^\infty}
 \left(\frac1{1-\nu}+\frac1{1-\nu/2}\right)<\infty,
\]
using $1-z^2\geq1-z$. Thus the bounded angular kernel assumption guarantees the gain estimates for Theorem~\ref{main}. For Theorem~\ref{main-local}, the analogous threshold is verified in Section~\ref{local-proof}. For the loss operator, the unweighted angular integral in~\eqref{D:Grad} already suffices.
\end{rem}

Throughout the remainder of Section~2 we assume $\gamma=-1-s$, $0<s<\kappa<1$, and $b\geq0$ with $\mathcal B_\nu<\infty$ for some $3\rho-\kappa<\nu<1$. In particular, these hypotheses hold for the bounded angular kernels of Theorem~\ref{main}. The local theorem uses separate exponents and angular estimates, as specified in Section~\ref{local-proof}.

The fractional derivative estimate used in the global construction is proved next.

\begin{lem}\label{fractional} 
Define $\lr{\Delta_y}=(1-\Delta_y)^{1/2}$.
For $\widetilde r',\widetilde p'$ and $r,p$ in Lemma~\ref{admissible}, we have
\begin{equation}\label{frac}
 \|\lr{\Delta_y}^\kappa Q^+(g,h)\|_{L_y^{\widetilde r'}L_w^{\widetilde p'}}
 \le C\|\lr{\Delta_y}^\kappa g\|_{L_y^rL_w^p}
        \|\lr{\Delta_y}^\kappa h\|_{L_y^rL_w^p}.
\end{equation}
\end{lem}
\begin{proof}
We first establish the estimates for smooth functions $g,h$, and then extend them by density.
By~\eqref{mainexponents} and~\eqref{dualmain}, we have  $2/p=(2-s)/3+1/\widetilde p'$ which is 
exactly~\eqref{gainvelocity} with $\mt{p}=\mt{q}=p$ and $\mt{r}=\widetilde p'$ when $\gamma=-1-s$.
Thus  \eqref{velocitygain} gives
\[
Q^+: L_w^p \times L_w^p\longrightarrow  L_w^{\widetilde p'}.
\]
H\"older's inequality then gives
\begin{equation}\label{end0}
 Q^+:L_y^{2\widetilde r'}(L_w^p)\times L_y^{2\widetilde r'}(L_w^p)\longrightarrow L_y^{\widetilde r'}(L_w^{\widetilde p'}).
\end{equation}
Define exponents $u$ and  $u^*$ by
\[
 \frac1u=\rho+\frac{1-\kappa}{6},\qquad \frac1{u^*}=\frac1u-\frac13.
\]
By \eqref{rholower} and the upper bound on $\rho$, $1<u<3$ and $u^*<\infty$. Also
\[
 \frac1{\widetilde r'}=\frac1u+\frac1{u^*},\qquad u<2\widetilde r'<u^*.
\]
Since $Q^+$ acts locally in $y$, we have
\[
 \partial_{y_j}Q^+(g,h)=Q^+(\partial_{y_j}g,h)+Q^+(g,\partial_{y_j}h),\;j=1,2,3.
\]
By Sobolev embedding $W_y^{1,u}(L_w^p)\hookrightarrow L_y^{u^*}(L_w^p)$,
\[
\begin{split}
\|\partial_{y_j}Q^+(g,h)\|_{L_y^{\tilde{r}'}L_w^{\tilde{p}'}} &\le C  ( \|\partial_{y_j}g\|_{L_y^uL_w^p}\|h\|_{L_y^{u^*}L_w^p} 
+ \|g\|_{L_y^{u^*}L_w^p}\|\partial_{y_j}h\|_{L_y^uL_w^p}) \\
&\le C\|g\|_{W_y^{1,u}L_w^p}\|h\|_{W_y^{1,u}L_w^p}.
 \end{split}
 \]
Applying H\"older's inequality in the spatial variable and using $u<2\widetilde r'<u^*$, we obtain
\[
\| Q^+(g,h)\|_{L_y^{\tilde{r}'}L_w^{\tilde{p}'}} \le C  \|g\|_{L_y^{2\widetilde r'} L_w^p}\|h\|_{L_y^{2\widetilde r'} L_w^p}
\leq C \|g\|_{W_y^{1,u}L_w^p}\|h\|_{W_y^{1,u} L_w^p}.
\]
Combining the preceding two estimates, we obtain
\begin{equation}\label{end1}
 Q^+:W_y^{1,u}(L_w^p)\times W_y^{1,u}(L_w^p)
 \longrightarrow W_y^{1,\widetilde r'}(L_w^{\widetilde p'}).
\end{equation}

Interpolating the bilinear bounds~\eqref{end0} and~\eqref{end1} with parameter $\kappa$ (see~\cite{BL,Amann}) gives
\begin{align*}
Q^+:\;&[L_y^{2\tilde r'}(L_w^p),W_y^{1,u}(L_w^p)]_\kappa
\times[L_y^{2\tilde r'}(L_w^p),W_y^{1,u}(L_w^p)]_\kappa\longrightarrow[L_y^{\tilde r'}(L_w^{\tilde p'}),W_y^{1,\tilde r'}(L_w^{\tilde p'})]_\kappa
\end{align*}
We denote the norm of the $L^P$-valued Bessel potential space by  $\|h\|_{H_y^{\theta,A}(L_w^P)}
=\|\lr{\Delta_y}^\theta h\|_{L_y^AL_w^P}$ for $1< A, P < \infty$, in particular $H_y^{0,A}L_w^P=L^A_yL^P_w$.
Since $1<P<\infty$, the Banach space $L_w^P$ has the UMD property. In particular, this applies to $P=p$ and $P=\widetilde p'$. The vector-valued Bessel potential theory (see~\cite[Sections~5.6.b--5.6.c]{HNVW16}) gives
\[
 H_y^{1,A}(L_w^P)=W_y^{1,A}(L_w^P),\qquad 1<A<\infty,
\]
with equivalent norms, and the complex interpolation identity
\[
 [H_y^{0,A_0}(L_w^P),H_y^{1,A_1}(L_w^P)]_\theta
 =H_y^{\theta,A_\theta}(L_w^P),\qquad
 \frac1{A_\theta}=\frac{1-\theta}{A_0}+\frac{\theta}{A_1},
\]
for $1<A_0,A_1<\infty$ and $0<\theta<1$. These identities apply to both mixed-norm interpolation couples above; in particular,
\begin{align*}
[L_y^{2\tilde r'}(L_w^p),W_y^{1,u}(L_w^p)]_\kappa
=[H^{0,2\tilde r'}(L^p),H^{1,u}(L^p)]_\kappa
=H^{\kappa,r}(L^p),
\end{align*}
since
\[
 \frac{1-\kappa}{2\widetilde r'}+\frac\kappa u
 =(1-\kappa)\left(\rho-\frac\kappa6\right)
 +\kappa\left(\rho+\frac{1-\kappa}{6}\right)=\rho=\frac{1}{r}.
\]
Similarly,
\begin{align*}
[L_y^{\tilde r'}(L_w^{\tilde p'}),W_y^{1,\tilde r'}(L_w^{\tilde p'})]_\kappa
=[H^{0,\tilde r'}(L^{\tilde p'}),H^{1,\tilde r'}(L^{\tilde p'})]_\kappa
=H^{\kappa,\tilde r'}(L^{\tilde p'}),
\end{align*}
Thus  \eqref{frac} is proved.

\end{proof}

Using the admissible triples in Lemma~\ref{admissible}, we define the following function spaces.
\begin{equation}\label{X-N}
\begin{split}
 X&=L_t^qL_x^rL_v^p, \qquad N=L_t^{\widetilde q'} L_x^{\widetilde r'}L_v^{\widetilde p'},\\
 X_2 &=L_t^{q_2}L_x^{r_2}L_v^{p_2}, \qquad N_2=L_t^{q_2'}L_x^{p_2}L_v^{r_2}.
\end{split}
\end{equation}

The solution spaces used below are
\begin{align}
\|h\|_{\Sspace}&=\|\J_t^\kappa h\|_{L_t^\infty([0,\infty);L^a_{x,v})}+\|\J_t^\kappa h\|_{X},\label{S}\\
 \|h\|_{\D }&=\|(1+t)^\kappa h\|_{L_t^qL_x^RL_v^p},\label{D}\\
 \|h\|_{\E_2 }&=\|h\|_{L_t^\infty([0,\infty);L^{a_2}_{x,v})}+\|h\|_{X_2}.\label{E}
\end{align}

By the definition in~\eqref{J}, we have the commutation identity
\begin{equation}\label{commute}
 \J_t^\kappa U(t-\tau)h(x,v)=U(t-\tau)\J_\tau^\kappa h(x,v),
\end{equation}
since both sides have the same Fourier transform
\[
(1+|\eta+(1+t)\xi|^2)^{\kappa/2} \widehat h(\xi,\eta+(t-\tau)\xi).
\]
Combining the isometry of $U(t)$ on $L^a_{x,v}$, the commutation identity~\eqref{commute}, and Proposition~\ref{Strichartz-est}, we obtain
\begin{equation}\label{linearS}
 \|U(t)f_0+WF\|_{\Sspace}
 \le C\bigl(\|\J_0^\kappa f_0\|_{L^a_{x,v}}+\|\J_t^\kappa F\|_N\bigr).
\end{equation}

For the gain operator, we have the following bilinear estimate.
\begin{lem}\label{shear}
We use admissible triples in Lemma~\ref{admissible}. For every $t\ge0$,
\begin{align}
 \|\J_t^\kappa Q^+(f,h)\|_{L_x^{\widetilde r'}L_v^{\widetilde p'}}
 &\le C(1+t)^{-\kappa}\|\J_t^\kappa f\|_{L_x^rL_v^p}\|\J_t^\kappa h\|_{L_x^rL_v^p},\label{transportedgain}\\
 \|f(t)\|_{L_x^RL_v^p}
 &\le C(1+t)^{-\kappa}\|\J_t^\kappa f(t)\|_{L_x^rL_v^p}.\label{transportedSob}
\end{align}
Consequently,
\begin{equation}\label{bilinear}
 \|\J_t^\kappa Q^+(f,h)\|_N\le CK_{s,\kappa}\|f\|_\Sspace\|h\|_\Sspace,
 \qquad \|f\|_\D\le C\|f\|_\Sspace.
\end{equation}
where the function spaces $N,\;\Sspace$ are defined in~\eqref{X-N},~\eqref{S}, and 
\begin{equation}\label{weight}
 K_{s,\kappa}=\|(1+t)^{-\kappa}\|_{L_t^m(0,\infty)}
 =\left(\frac{s+\kappa}{\kappa-s}\right)^{(s+\kappa)/2},\; m=2/(s+\kappa).
\end{equation}
\end{lem}
\begin{proof}
For fixed $t$, we take $\lambda=1+t$ and define the shear--dilation operator $T_\lambda$ by
\[
 T_\lambda h(t,y,w)=h(t,\lambda y,w+y).
\]
Then we have 
\[
 \lr{\Delta_y}^\kappa T_\lambda f=T_\lambda\J_t^\kappa f,
 \qquad Q^+(T_\lambda f,T_\lambda h)=T_\lambda Q^+(f,h).
\]
The first equality holds since both sides have the same Fourier transform
\[
\lambda^{-3}(1+|\xi|^2)^{\kappa/2} \widehat{f} (t,\frac{\xi-\eta}{\lambda},\eta),
\]
and the second equality follows from the locality of $Q^+$ in the spatial variable and its translation invariance in the velocity variable.
We also note that 
\[
 \|T_\lambda H\|_{L_y^AL_w^P}=\lambda^{-3/A}\|H\|_{L_x^AL_v^P}.
\]

Using the preceding identities and Lemma~\ref{fractional}, we have
\begin{align*}
 \|\J_t^\kappa Q^+(f,h)\|_{L_x^{\widetilde r'}L_v^{\widetilde p'}}
 &=\lambda^{3/\widetilde r'}
 \|\lr{\Delta_y}^\kappa Q^+(T_\lambda f,T_\lambda h)\|_{L_y^{\widetilde r'}L_w^{\widetilde p'}}\\
 &\leq C\lambda^{3/\widetilde r'}
 \|\lr{\Delta_y}^\kappa T_\lambda f\|_{L_y^rL_w^p}
 \|\lr{\Delta_y}^\kappa T_\lambda h\|_{L_y^rL_w^p}\\
 &= C\lambda^{3/\widetilde r'-6/r}
 \|\J_t^\kappa f\|_{L_x^rL_v^p}
 \|\J_t^\kappa h\|_{L_x^rL_v^p}.
\end{align*}
Since $\lambda^{3/{\widetilde r'}-6/r}=\lambda^{-\kappa}$, \eqref{transportedgain} is proved. 

From $1/r=\rho>\kappa/3$ and $1/R=1/r-\kappa/3$, we have the Sobolev embedding 
$H_y^{\kappa,r}(L_w^p)\hookrightarrow L_y^R(L_w^p)$. Thus 
\[
\begin{split}
& \|f(t)\|_{L_x^RL_v^p}=\lambda^{3/R} \|T_\lambda f(t)\|_{L_y^RL_w^p} \leq  
C\lambda^{3/R} \| \lr{\Delta_y}^\kappa  T_\lambda f(t)\|_{L_y^rL_w^p} \\
&= C\lambda^{3/R} \| T_\lambda \J_t^\kappa f(t)\|_{L_y^rL_w^p}=C\lambda^{3/R-3/r} \|  \J_t^\kappa f(t)\|_{L_x^rL_v^p}.
\end{split}
\]
Since  $\lambda^{3/R-3/r}=\lambda^{-\kappa}$,~\eqref{transportedSob} is proved.

Since
\[
 \frac1{\widetilde q'}=\frac2q+\frac{s+\kappa}{2}=\frac2q+\frac1m,
 \qquad \kappa m=\frac{2\kappa}{s+\kappa}>1,
\]
Applying H\"older's inequality in time to~\eqref{transportedgain}
proves the first assertion in \eqref{bilinear} and verifies the weight constant in \eqref{weight}; 
the second assertion follows by taking the time norm in~\eqref{transportedSob}.
\end{proof}

\begin{rem}\label{blowup}
Recall that
\[
K_{s,\kappa}=\left(\frac{s+\kappa}{\kappa-s}\right)^{(s+\kappa)/2}.
\]
Since $0<s<\kappa<1$, we have $\kappa-s\to0$ as $s\uparrow1$. Consequently,
\[
K_{s,\kappa}\longrightarrow\infty\qquad\text{as }s\uparrow1.
\]
Therefore, the present global argument breaks down at $\gamma=-2$, and additional ideas are required to treat the very soft potential range $-3<\gamma\leq-2$.
\end{rem}

\begin{lem}\label{auxiliary}
Recall the function spaces $N_2,\;\D,\;X_2$ defined in~\eqref{X-N},~\eqref{D}. Then we have
\begin{equation}\label{auxbound}
 \begin{aligned}
 &\|Q^+(f,h)\|_{N_2}+\|Q^+(h,f)\|_{N_2}+\|Q^-(f,h)\|_{N_2}\\
 &\hspace{25mm}\le CK_{s,\kappa}\|f\|_{\D}\|h\|_{X_2}.
 \end{aligned}
\end{equation}
Write $Q^-(f,h)=fL(h)$.  There is a finite $b_*>1$ with
\begin{equation}\label{frequency}
 \frac1{b_*}=\frac1{r_2}-\frac1p>0,
 \qquad \|L(h)\|_{L_t^{q_2}L_x^{r_2}L_v^{b_*}}\le C\|h\|_{X_2}.
\end{equation}
\end{lem}
\begin{proof}
The strict lower bound in \eqref{a2interval} implies $1/r_2>1/p$. Thus $1/b_*=1/r_2-1/p\in(0,1)$.  From~\eqref{auxexponents},
\[
 \frac1{b_*}=\frac1{p_2}-\frac{2-s}{3}.
\]
The Hardy--Littlewood--Sobolev inequality for the Riesz kernel $|v|^{-1-s}$ therefore gives $L:L_v^{p_2}\to L_v^{b_*}$ and proves \eqref{frequency}. Applying H\"older's inequality to $Q^-(f,h)$ yields
\[
 \|Q^-(f,h)\|_{L_v^{r_2}}\le C\|f\|_{L_v^p}\|h\|_{L_v^{p_2}}.
\]
The gain estimates in the velocity variable in~\eqref{auxbound}  follow from \eqref{velocitygain}, using
$1/p+1/p_2=(2-s)/3+1/r_2$. H\"older's inequality in the spatial variable applies because $1/p_2=1/R+1/r_2$. 
Each output is consequently bounded at time $t$ by
\[
 C(1+t)^{-\kappa}\|(1+t)^\kappa f(t)\|_{L_x^RL_v^p}
 \|h(t)\|_{L_x^{r_2}L_v^{p_2}}.
\]
The time identity
\[
 \frac1{q_2'}=\frac1q+\frac1{q_2}+\frac1m
\]
together with H\"older's inequality, completes the proof.
\end{proof}

The order of the inputs in the loss estimate~\eqref{auxbound} is essential. Since
 $$\frac1{p_2}>\frac{2-s}{3}>\frac1p,$$  the Hardy-Littlewood-Sobolev inequality applies to the 
 convolution factor $h$ in $Q^-(f,h)=fL(h)$. In the comparison argument we retain $Q^-(h,f)=hL(f)$ on the left as a damping term when $f\geq0$.

In particular,
\begin{equation}\label{energy2}
 \|U(t)h+W(t)F\|_{\E_2}
 \le C(\|h\|_{L^{a_2}_{x,v}}+\|F\|_{N_2}).
\end{equation}

\subsection{Characteristic integrals and inverse Bessel potential} 
For nonnegative sources, the continuous representatives agree with the pointwise characteristic integrals, as shown in Lemma~\ref{profiles} below.  We also need Lemma~\ref{inverse-bessel} as auxiliary tool for applying Lemma~\ref{profiles}.


The following lemma provides the transport-profile estimates needed to establish continuity and scattering.
\begin{lem}\label{profiles}
Let $(A,\mathcal N)=(a,N)$ or $(a_2,N_2)$ and $F\in\mathcal N$. For each $t\geq 0$, we define 
$P_F(t)\in L^A_{x,v}$ by duality, i.e.,
\[
\lr{P_F(t), h}_{x,v}=\int_0^t \lr{F(\tau),U(\tau)h}_{x,v}\,d\tau,\;\;h\in L^{A'}_{x,v}.
\]
 Then $P_F\in C([0,\infty);L^A_{x,v})$ and, for $0\le u\le w<\infty$,
\[
\|P_F(w)-P_F(u)\|_{L^A_{x,v}}
\le C\|\mathbf1_{[u,w]}F\|_{\mathcal N}.
\]
There exists $P_{F,\infty}\in L^A_{x,v}$ such that
\[
\|P_F(t)-P_{F,\infty}\|_{L^A_{x,v}}
\le C\|\mathbf1_{[t,\infty)}F\|_{\mathcal N}\longrightarrow0
\qquad(t\to\infty).
\]
The constant $C$ is independent of $u,w,t,F$. Moreover, for each fixed $t$, 
$P_F(t)$ agrees almost everywhere with its characteristic integral, i.e.,
\begin{equation}\label{characteristic}
P_F(t,x,v)=\int_0^t U(-\tau) F(\tau)\,d\tau.
\qquad\text{a.e. }(x,v).
\end{equation}
 \end{lem}
\begin{proof} By Lemma~\ref{admissible}, $\mathcal N'$ is admissible with harmonic mean $A'$. 
By H\"older's inequality and the homogeneous Strichartz estimate,
\begin{align*}
\left|\int_u^w\langle F(\tau),U(\tau)h\rangle\,d\tau\right|
\le \|\mathbf1_{[u,w]}F\|_{\mathcal N}
       \|U(\cdot)h\|_{\mathcal N'}
\le C\|\mathbf1_{[u,w]}F\|_{\mathcal N}\|h\|_{L^{A'}}.
\end{align*}
Duality yields
\begin{align*}
\|P_F(w)-P_F(u)\|_{L^A_{x,v}}
&=\sup_{\|h\|_{L^{A'}}\le1}
\left|\int_u^w\langle F(\tau),U(\tau)h\rangle\,d\tau\right|\\
&\le C\|\mathbf1_{[u,w]}F\|_{\mathcal N}.
\end{align*}
By the absolute continuity of the time norm,
\begin{align*}
\|P_F(t')-P_F(t)\|_{L^A}
&\le C\|\mathbf1_{[\min(t,t'),\max(t,t')]}F\|_{\mathcal N}
\longrightarrow0\qquad(t'\to t),\\
\sup_{w\ge u}\|P_F(w)-P_F(u)\|_{L^A}
&\le C\|\mathbf1_{[u,\infty)}F\|_{\mathcal N}
\longrightarrow0\qquad(u\to\infty).
\end{align*}
Thus, by completeness of $L^A_{x,v}$,
\[
P_F\in C([0,\infty);L^A_{x,v}),\qquad
P_{F,\infty}:=\lim_{w\to\infty}P_F(w)\quad\text{in }L^A_{x,v},
\]
and
\begin{align*}
\|P_F(t)-P_{F,\infty}\|_{L^A}
=\lim_{w\to\infty}\|P_F(t)-P_F(w)\|_{L^A}
\le C\|\mathbf1_{[t,\infty)}F\|_{\mathcal N}\longrightarrow0.
\end{align*}
Since $F\in\mathcal N\subset L^1_{\rm loc}$, for $R>0$ and $t<\infty$,
\begin{align*}
&\int_{B_R\times B_R}\int_0^t |F(\tau,x+\tau v,v)|\,d\tau\,dx\,dv
=\int_0^t\int_{B_R}\int_{B_R+\tau v}|F(\tau,y,v)|\,dy\,dv\,d\tau\\
&\le\int_0^t\int_{B_R}\int_{B_{(1+t)R}}|F(\tau,y,v)|\,dy\,dv\,d\tau<\infty,
\end{align*}
where $B_R=\{y\in\R^3:|y|\le R\}$. Hence, by Fubini,
\[
\widetilde P_F(t,x,v):=\int_0^t F(\tau,x+\tau v,v)\,d\tau
\in L^1_{\rm loc}(\R^6)
\]
for each fixed $t$. For every $h\in C_c^\infty(\R^6)$,
\begin{align*}
\langle\widetilde P_F(t),h\rangle
&=\int_0^t\int_{\R^6}F(\tau,x+\tau v,v)\overline{h(x,v)}\,dx\,dv\,d\tau\\
&=\int_0^t\int_{\R^6}F(\tau,y,v)\overline{h(y-\tau v,v)}\,dy\,dv\,d\tau\\
&=\int_0^t\langle F(\tau),U(\tau)h\rangle\,d\tau
=\langle P_F(t),h\rangle.
\end{align*}
Consequently,
\[
P_F(t,x,v)=\int_0^t F(\tau,x+\tau v,v)\,d\tau
\qquad\text{a.e. }(x,v).
\]
\end{proof}

\begin{lem}[Inverse Bessel potential and completeness]\label{inverse-bessel}
Let $\kappa>0$ and $t\ge0$. For $1\le b,c<\infty$ and $H\in L_x^bL_v^c$, the inverse directional Bessel potential defined by~\eqref{J} satisfies
\[
\|\J_t^{-\kappa}H\|_{L_x^bL_v^c}\le \|H\|_{L_x^bL_v^c}.
\]
The estimate holds with constant one, uniformly in $t$. In particular, for the spaces defined in~\eqref{X-N} and~\eqref{S},
\[
\|\J_t^{-\kappa}H\|_X\le\|H\|_X,\qquad
\|\J_t^{-\kappa}H\|_N\le\|H\|_N,
\qquad
\|\J_t^{-\kappa}H\|_{L_t^\infty L^a_{x,v}}
\le\|H\|_{L_t^\infty L^a_{x,v}}.
\]
Consequently, $\Sspace$ is a Banach space and every $g\in\Sspace$ satisfies
\[
\|g\|_X+\|g\|_{L_t^\infty L^a_{x,v}}\le\|g\|_{\Sspace}.
\]
\end{lem}
\begin{proof}
Let $G_\kappa$ be the classical Bessel kernel on $\R^3$. By Aronszajn and Smith~\cite[Chapter II, Section 4, (4.6)--(4.6$'$)]{AS61}, under the Fourier normalization in~\eqref{Fourier},
\[
G_\kappa\ge0,\qquad \|G_\kappa\|_{L^1(\R^3)}=1,\qquad
\widehat G_\kappa(\zeta)=(1+|\zeta|^2)^{-\kappa/2}.
\]
Put $\lambda=1+t$. For Schwartz $H$, we have
\begin{align*}
&\mathcal F_{x,v}\left[\int_{\R^3}G_\kappa(z)H(x-\lambda z,v-z)\,dz\right](\xi,\eta)\\
&\quad=\widehat G_\kappa(\eta+\lambda\xi)\widehat H(\xi,\eta)\\
&\quad=\widehat{{\J}_t^{-\kappa}H}(\xi,\eta).
\end{align*}
Hence
\[
\J_t^{-\kappa}H(x,v)=\int_{\R^3}G_\kappa(z)H(x-\lambda z,v-z)\,dz.
\]
By Minkowski's inequality and translation invariance,
\begin{align*}
\|\J_t^{-\kappa}H\|_{L_x^bL_v^c}
&\le\int_{\R^3}G_\kappa(z)\|H(x-\lambda z,v-z)\|_{L_x^bL_v^c}\,dz\\
&=\|H\|_{L_x^bL_v^c}.
\end{align*}
Density extends the formula and estimate to $H\in L_x^bL_v^c$.
Taking the corresponding norms in time gives
\[
\|\J_t^{-\kappa}H\|_X\le\|H\|_X,\qquad
\|\J_t^{-\kappa}H\|_N\le\|H\|_N,
\qquad
\|\J_t^{-\kappa}H\|_{L_t^\infty L^a_{x,v}}\le\|H\|_{L_t^\infty L^a_{x,v}}.
\]
Since $\J_t^{-\kappa}\J_t^\kappa g=g$ in spatial tempered distributions for a.e. $t$, we obtain
\begin{align*}
\|g\|_X+\|g\|_{L_t^\infty L^a_{x,v}}
&\le\|\J_t^\kappa g\|_X+\|\J_t^\kappa g\|_{L_t^\infty L^a_{x,v}}
=\|g\|_{\Sspace}.
\end{align*}
For completeness, let
\[
Y=X\cap L_t^\infty L^a_{x,v},\qquad
\|H\|_Y=\|H\|_X+\|H\|_{L_t^\infty L^a_{x,v}}.
\]
The space $Y$ is Banach, since both component spaces are Banach and embed continuously into $L^1_{\rm loc}$ by mixed H\"older's inequality. By~\eqref{S} and the preceding estimates,
\[
\J_t^\kappa:\Sspace\longrightarrow Y,\qquad
\|\J_t^\kappa g\|_Y=\|g\|_{\Sspace}.
\]
For every $H\in Y$, the integral representation gives a measurable function $g=\J_t^{-\kappa}H$ with $\J_t^\kappa g=H$ for a.e. $t$. Thus $g\in\Sspace$, and $\J_t^\kappa$ is an isometric isomorphism with inverse $\J_t^{-\kappa}$. Consequently, $\Sspace$ is a Banach space.
\end{proof}

\section{The gain-only Boltzmann equation}\label{gain-only-section}

Throughout this section and Subsections~\ref{iteration-section}--\ref{continuity-section}, we assume $\delta=\|\J_0^\kappa f_0\|_{L^a_{x,v}}\le\varepsilon$ and $M=\|f_0\|_{L^{a_2}_{x,v}}$, as in \eqref{data}. Write $\lambda(t)=1+t$. The spaces $X,N,X_2,N_2,\Sspace,\D,\E_2$ are those of Section 2; an interval in parentheses means restriction of the time norm to that interval. In particular, $\E_2(I)$ includes the $L_t^\infty(I;L^{a_2}_{x,v})$ norm. We use $L^A=L^A_{x,v}$ and $\widetilde r'=R_0$, $\widetilde p'=P_0$.
For $I=[t_0,t_1)$ put
\[
 W_{t_0}F(t)=\int_{t_0}^t U(t-\tau)F(\tau)\,d\tau,\qquad W=W_0.
\]
By Proposition~\ref{Strichartz-est} and Lemma~\ref{profiles},
\begin{equation}\label{energy-local}
\|U(t-t_0)h+W_{t_0}F\|_{\E_2(I)}\le C(\|h\|_{L^{a_2}_{x,v}}+\|F\|_{N_2(I)}).
\end{equation}
Indeed the Strichartz estimate follows by time translation and zero extension of the forcing; the energy bound follows by applying Lemma~\ref{profiles} to the zero extension and using the isometry of $U(t)$. The auxiliary bilinear estimate \eqref{auxbound} holds on every $I$ by zero extension of both inputs, with the same constant.
\subsection{Construction and estimates of the gain-only upper solution}

\begin{prop}\label{majorant}
Under the hypotheses of Theorem~\ref{main}, there exists a nonnegative global gain-only solution
\begin{equation}\label{Geq}
f_+=U(t)f_0+WQ^+(f_+,f_+),
\end{equation}
with
\begin{equation}\label{Gbounds}
\|f_+\|_{\Sspace}+\|f_+\|_{\D}\le C\delta,\qquad \|f_+\|_{\E_2}\le CM.
\end{equation}
Moreover $f_+\in C([0,\infty);L^a_{x,v}\cap L^{a_2}_{x,v})$ and there exists $f_{+,\infty}\in L^a_{x,v}\cap L^{a_2}_{x,v}$ with $\J_0^\kappa f_{+,\infty}\in L^a_{x,v}$ such that
\[
\|U(-t)f_+(t)-f_{+,\infty}\|_{L^{a_2}_{x,v}}+\|\J_0^\kappa(U(-t)f_+(t)-f_{+,\infty})\|_{L^a_{x,v}}\longrightarrow0.
\]
\end{prop}
\begin{proof}
Define $\mathcal T g=U(t)f_0+WQ^+(g,g)$ for $g\in\Sspace$. By~\eqref{bilinear}, $\J_t^\kappa Q^+(g,g)\in N$. Lemma~\ref{inverse-bessel}, applied with the mixed exponents defining $N$, therefore gives
\[
 \|Q^+(g,g)\|_N
 =\|\J_t^{-\kappa}\J_t^\kappa Q^+(g,g)\|_N
 \le \|\J_t^\kappa Q^+(g,g)\|_N<\infty.
\]
Here the inverse identity holds in spatial tempered distributions for almost every $t$. Consequently, Lemma~\ref{profiles} defines $WQ^+(g,g)(t)=U(t)P_{Q^+(g,g)}(t)$ in $L^a_{x,v}$ for every $t$, with the characteristic interpretation given there. In particular, the Duhamel map is well-defined on the whole of $\Sspace$, without any auxiliary $\E_2$ assumption. By \eqref{linearS} and \eqref{bilinear}, absorbing the fixed factor $K_{s,\kappa}$ into the constant,
\begin{align*}
\left\|\mathcal T g\right\|_{\Sspace}&\le C_0\delta+C_1\left\|g\right\|_{\Sspace}^2,\\
\left\|\mathcal T g-\mathcal T h\right\|_{\Sspace}&\le C_1(\left\|g\right\|_{\Sspace}+\left\|h\right\|_{\Sspace})\left\|g-h\right\|_{\Sspace}.
\end{align*}
The second estimate follows by writing $Q^+(g,g)-Q^+(h,h)=Q^+(g-h,g)+Q^+(h,g-h)$; no symmetry is needed. Take $C_0\ge1$, $B=2C_0\delta$ and choose $\varepsilon$ so that $4C_0C_1\varepsilon\le1/2$. For $\left\|g\right\|_{\Sspace}\le B$,
\[
\left\|\mathcal T g\right\|_{\Sspace}\le B/2+C_1B^2\le B,
\qquad 2C_1B\le1/2.
\]
The space $\Sspace$ is complete by Lemma~\ref{inverse-bessel}. Thus $\mathcal T$ maps the closed ball into itself and is a contraction there. Starting at $u_0=U(t)f_0$, the Picard sequence $u_{n+1}=\mathcal T u_n$ converges in $\Sspace$ to $f_+$ and
\begin{equation}
f_+=U(t)f_0+WQ^+(f_+,f_+),\qquad
\left\|f_+\right\|_{\Sspace}+\left\|f_+\right\|_{\D}\le C\delta,
\label{fplus}
\end{equation}
where we have used $\left\|f_+\right\|_{\D}\leq C \left\|f_+\right\|_{\Sspace}$ by~\eqref{bilinear}. 

Since $f_0\ge0$, we have $u_0=U(t)f_0\ge0$. The auxiliary estimate below applies independently of positivity and gives $u_n\in\E_2$ and $F_n:=Q^+(u_n,u_n)\in N_2$ for every $n$, by induction from $u_0\in\E_2$. Suppose that $u_n\ge0$. Then $F_n\ge0$. For every $0\le h\in L^{a_2'}_{x,v}$, the duality definition in Lemma~\ref{profiles} gives
\[
\lr{P_{F_n}(t),h}_{x,v}
=\int_0^t\lr{F_n(\tau),U(\tau)h}_{x,v}\,d\tau\ge0,
\]
since $U(\tau)h\ge0$. Thus $P_{F_n}(t)\ge0$ a.e., and
\[
WF_n(t)=U(t)P_{F_n}(t)\ge0,
\qquad u_{n+1}=U(t)f_0+WF_n\ge0.
\]
By induction, $u_n\ge0$ for every $n$. To show that nonnegativity is preserved in the limit,
the property of $\J_t^{-\kappa}$ in Lemma~\ref{inverse-bessel} gives
\begin{align*}
\left\|u_n-f_+\right\|_X&=\left\|\J_t^{-\kappa}\J_t^\kappa(u_n-f_+)\right\|_X\\
&\le\left\|\J_t^\kappa(u_n-f_+)\right\|_X\le\left\|u_n-f_+\right\|_{\Sspace}\longrightarrow0.
\end{align*}
Choose an increasing subsequence $(n_j)$ such that
\[
\|u_{n_j}-f_+\|_X\le 2^{-j}.
\]
By Minkowski's inequality and monotone convergence in the mixed norm,
\[
\left\|\sum_{j=1}^\infty |u_{n_j}-f_+|\right\|_X
\le \sum_{j=1}^\infty\|u_{n_j}-f_+\|_X\le 1.
\]
Thus the series is finite almost everywhere, and
\[
u_{n_j}\longrightarrow f_+\qquad\text{a.e. in }[0,\infty)\times\R^6.
\]
Since $u_{n_j}\ge0$, we obtain $f_+\ge0$. We retain this subsequence for the Fatou argument below.

We next establish the auxiliary estimate mentioned above.
 Each iterate has $\left\|u_n\right\|_{\D}\le C\delta$ by \eqref{bilinear}. 
 The initial iterate obeys $\left\|u_0\right\|_{\E_2}\le C_2M$ by \eqref{energy2}. Inductively, \eqref{auxbound} and \eqref{energy2} give
\[
\left\|u_{n+1}\right\|_{\E_2}\le C_2M+C_3\delta\left\|u_n\right\|_{X_2}
\le C_2M+C_3\delta\left\|u_n\right\|_{\E_2}.
\]
After decreasing $\varepsilon$ so that $C_3\varepsilon\le1/2$, induction gives $\left\|u_n\right\|_{\E_2}\le2C_2 M$. 
Write $u_j=u_{n_j}$ for the almost everywhere convergent subsequence. Fubini ensures that for almost every $(t,x)$, convergence holds for almost every $v$. Define
\[
A_j(t,x)=\left(\int |u_j(t,x,v)|^{p_2}\,dv\right)^{1/p_2},\qquad A(t,x)=\left\|f_+(t,x,\cdot)\right\|_{L_v^{p_2}}.
\]
Applying Fatou's lemma in the velocity variable gives $A\le\liminf_j A_j$. Thus $A^{r_2}\le\liminf_j A_j^{r_2}$, and applying Fatou's lemma in the spatial variable yields
\[
B(t):=\left\|A(t,\cdot)\right\|_{L_x^{r_2}}\le\liminf_j\left\|A_j(t,\cdot)\right\|_{L_x^{r_2}}=:\liminf_j B_j(t).
\]
Raising both sides to the power $q_2$ and applying Fatou's lemma in time gives
\[
\left\|f_+\right\|_{X_2}\le\liminf_j\left\|u_j\right\|_{X_2}.
\]
Similarly, for almost every $t$,
\[
\left\|f_+(t)\right\|_{L^{a_2}_{x,v}}\le\liminf_j\left\|u_j(t)\right\|_{L^{a_2}_{x,v}}\le\liminf_j\left\|u_j\right\|_{L_t^\infty L^{a_2}_{x,v}}.
\]
The latter inequality holds on a common full-measure set of times, since there are only countably many $j$. 
Combining the preceding estimates and taking the essential supremum in time yields
\begin{equation}\label{upperE}
\left\|f_+\right\|_{\E_2}\le\liminf_j\left\|u_j\right\|_{\E_2}\le2C_2M.
\end{equation}
In particular, \eqref{auxbound} and \eqref{frequency} imply
\begin{equation}\label{sources}\begin{aligned}
\left\|Q^+(f_+,f_+)\right\|_{N_2}+\left\|Q^-(f_+,f_+)\right\|_{N_2}&\le C\delta M,\\
\left\|L(f_+)\right\|_{L_t^{q_2}L_x^{r_2}L_v^{b_*}}&\le CM.
\end{aligned}\end{equation}
No smallness assumption on $M$ is required.

Finally, we establish the continuity and scattering properties of $f_+$.
By \eqref{auxbound}, \eqref{fplus}, \eqref{upperE}, and \eqref{bilinear},
\begin{align*}
\|Q^+(f_+(\tau),f_+(\tau))\|_{N_2}&\le CK_{s,\kappa}\|f_+\|_{\D}\|f_+\|_{X_2}\le C\delta M,\\
\|\J_\tau^\kappa Q^+(f_+(\tau),f_+(\tau))\|_N&\le CK_{s,\kappa}\|f_+\|_{\Sspace}^2\le C\delta^2.
\end{align*}
Thus $Q^+(f_+(\tau),f_+(\tau))\in N_2$ and $\J_\tau^\kappa Q^+(f_+(\tau),f_+(\tau)) \in N$.

By the mild formulation of the gain-only equation and the group law of $U(t)$,
\[
U(-t)f_+(t)=f_0+\int_0^t U(-\tau)Q^+(f_+(\tau),f_+(\tau))\,d\tau.
\]
By Lemma~\ref{profiles} with $(A,\mathcal N)=(a_2,N_2)$, this formula defines a representative satisfying
\begin{align*}
U(-t)f_+(t)\in C([0,\infty);L^{a_2}_{x,v}),\\
f_{+,\infty}^{(2)}:=f_0+\int_0^{\infty} U(-\tau)Q^+(f_+(\tau),f_+(\tau))\,d\tau\in L^{a_2}_{x,v},
\end{align*}
Moreover, as $t\to\infty$,
\begin{equation}\label{upper-tail2}
\|U(-t)f_+(t)-f_{+,\infty}^{(2)}\|_{L^{a_2}_{x,v}}
\le C\|\mathbf1_{[t,\infty)}(\tau)Q^+(f_+(\tau),f_+(\tau))\|_{N_2}\longrightarrow0.
\end{equation}

By \eqref{commute},
\[
\J_0^\kappa U(-\tau)=U(-\tau)\J_\tau^\kappa,
\qquad U(\tau)\J_0^\kappa=\J_\tau^\kappa U(\tau).
\]
Using the duality definition in Lemma~\ref{profiles}, for every $\varphi\in\mathscr S(\R^6)$,
\begin{align*}
&\bigg\langle\J_0^\kappa\int_0^t U(-\tau)Q^+(f_+(\tau),f_+(\tau))\,d\tau,\varphi\bigg\rangle\\
&=\bigg\langle\int_0^t U(-\tau)Q^+(f_+(\tau),f_+(\tau))\,d\tau,\J_0^\kappa\varphi\bigg\rangle\\
&=\int_0^t\langle Q^+(f_+(\tau),f_+(\tau)),U(\tau)\J_0^\kappa\varphi\rangle\,d\tau\\
&=\int_0^t\langle Q^+(f_+(\tau),f_+(\tau)),\J_\tau^\kappa U(\tau)\varphi\rangle\,d\tau\\
&=\int_0^t\langle \J_\tau^\kappa Q^+(f_+(\tau),f_+(\tau)),U(\tau)\varphi\rangle\,d\tau\\
&=\bigg\langle\int_0^t U(-\tau)\J_\tau^\kappa Q^+(f_+(\tau),f_+(\tau))\,d\tau,\varphi\bigg\rangle.
\end{align*}
Here the multipliers preserve the Schwartz space and are self-adjoint under the distributional pairing; the time integrals are justified by the dual estimates of Lemma~\ref{profiles}. Consequently, in $\mathscr S'(\R^6)$,
\begin{equation}\label{upper-diffprofile}
\begin{aligned}
\J_0^\kappa U(-t)f_+(t)
&=\J_0^\kappa f_0+\int_0^t U(-\tau)\J_\tau^\kappa Q^+(f_+(\tau),f_+(\tau))\,d\tau.
\end{aligned}
\end{equation}
By Lemma~\ref{profiles} with $(A,\mathcal N)=(a,N)$,
\[
\begin{gathered}
\J_0^\kappa U(-t)f_+(t)\in C([0,\infty);L^a_{x,v}),\\
\J_0^\kappa f_0+\int_0^\infty U(-\tau)\J_\tau^\kappa Q^+(f_+(\tau),f_+(\tau))\,d\tau\in L^a_{x,v},
\end{gathered}
\]
and
\begin{equation}\label{upper-tail1}
\begin{aligned}
&\left\|\J_0^\kappa U(-t)f_+(t)-\J_0^\kappa f_0
-\int_0^\infty U(-\tau)\J_\tau^\kappa Q^+(f_+(\tau),f_+(\tau))\,d\tau \right\|_{L^a_{x,v}}\\
&\qquad\le C\|\mathbf1_{[t,\infty)}\J_\tau^\kappa Q^+(f_+(\tau),f_+(\tau))\|_N\longrightarrow0.
\end{aligned}
\end{equation}

By Lemma~\ref{inverse-bessel}, $\J_0^{-\kappa}$ is a contraction on $L^a_{x,v}$. Applying it to \eqref{upper-diffprofile} in $\mathscr S'$ gives, for every $t\ge0$,
\[
U(-t)f_+(t)=\J_0^{-\kappa}\left(\J_0^\kappa f_0+\int_0^t U(-\tau)\J_\tau^\kappa Q^+(f_+(\tau),f_+(\tau))\,d\tau\right).
\]
Set
\[
f_{+,\infty}^{(1)}=\J_0^{-\kappa}\left(\J_0^\kappa f_0+\int_0^\infty U(-\tau)\J_\tau^\kappa Q^+(f_+(\tau),f_+(\tau))\,d\tau\right).
\]
Letting $t\to t_0$ and $t\to\infty$, respectively, we obtain
\[
\begin{split}
&\|U(-t)f_+(t)-U(-t_0)f_+(t_0)\|_{L^a_{x,v}} 
\le\|\J_0^{\kappa}(U(-t)f_+(t)-U(-t_0)f_+(t_0))\|_{L^a_{x,v}}\longrightarrow0,\\
&\|U(-t)f_+(t)-f_{+,\infty}^{(1)}\|_{L^a_{x,v}} 
\le\|\J_0^{\kappa}(U(-t)f_+(t)-f_{+,\infty}^{(1)})\|_{L^a_{x,v}}\longrightarrow0.
\end{split}
\]
By uniqueness of distributional limits,
\[
\begin{gathered}
f_{+,\infty}^{(1)}=f_{+,\infty}^{(2)}=:f_{+,\infty}\in L^a_{x,v}\cap L^{a_2}_{x,v},\\
\J_0^\kappa f_{+,\infty}=\J_0^\kappa f_0+\int_0^\infty U(-\tau)\J_\tau^\kappa Q^+(f_+(\tau),f_+(\tau))\,d\tau\in L^a_{x,v}.
\end{gathered}
\]
Combining \eqref{upper-tail2} and \eqref{upper-tail1}, we obtain
\begin{align*}
&\|U(-t)f_+(t)-f_{+,\infty}\|_{L^{a_2}_{x,v}}
+\|\J_0^\kappa(U(-t)f_+(t)-f_{+,\infty})\|_{L^a_{x,v}}\\
&\qquad\le C\big(\|\mathbf1_{[t,\infty)}Q^+(f_+(\tau),f_+(\tau))\|_{N_2}\\
&\qquad\qquad+\|\mathbf1_{[t,\infty)}\J_\tau^\kappa Q^+(f_+(\tau),f_+(\tau))\|_N\big)\longrightarrow0.
\end{align*}

Since $t\mapsto U(-t)f_+(t)$ belongs to $C([0,\infty);L^a_{x,v}\cap L^{a_2}_{x,v})$, the isometry property and strong continuity of $U(t)$ yield, for $A=a$ or $a_2$,
\begin{align*}
\|f_+(t)-f_+(t_0)\|_{L^A_{x,v}}
&\le\|U(-t)f_+(t)-U(-t_0)f_+(t_0)\|_{L^A_{x,v}}\\
&\quad+\|(U(t-t_0)-I)U(-t_0)f_+(t_0)\|_{L^A_{x,v}}\longrightarrow0.
\end{align*}
Thus $f_+\in C([0,\infty);L^a_{x,v}\cap L^{a_2}_{x,v})$. By the isometry property of the transport group and \eqref{commute},
\begin{align*}
\|f_+(t)-U(t)f_{+,\infty}\|_{L^{a_2}_{x,v}}
&=\|U(-t)f_+(t)-f_{+,\infty}\|_{L^{a_2}_{x,v}}\to0,\\
\|\J_t^\kappa(f_+(t)-U(t)f_{+,\infty})\|_{L^a_{x,v}}
&=\|\J_0^\kappa(U(-t)f_+(t)-f_{+,\infty})\|_{L^a_{x,v}}\to0.
\end{align*}

The same convergence without the Bessel potential in $L^a_{x,v}$ follows by Lemma~\ref{inverse-bessel}. This proves scattering of the upper solution, where scattering is understood as convergence of the transport profile $U(-t)f_+(t)$.

\end{proof}

\section{The full Boltzmann equation}\label{full-section}

\subsection{The monotone Kaniel--Shinbrot iteration}\label{iteration-section}

The Kaniel--Shinbrot iteration below requires solving linear damped transport equations whose coefficients and sources are bounded by the collision frequency and suitable multiples of the gain and loss terms of the upper solution $f_+$. The following lemma ensures that these quantities are locally integrable along almost every characteristic, and establishes the characteristic formula, positivity, and the comparison principle needed to construct the monotone iterates.

\begin{lem}[Characteristic integrability and the damped transport formula]\label{characteristic-damped}
Let $f_+$ be the gain-only upper solution of Proposition~\ref{majorant}. For almost every $(y,v)\in\R^6$ and every $T<\infty$,
\[
\int_0^T\big[L(f_+)+Q^+(f_+,f_+)+Q^-(f_+,f_+)\big](t,y+tv,v)\,dt<\infty.
\]
Let $c,H$ be nonnegative measurable functions satisfying, for some finite constant $C_H\ge0$,
\[
0\le c\le L(f_+),\qquad
0\le H\le C_H\big[Q^+(f_+,f_+)+Q^-(f_+,f_+)\big].
\]
For nonnegative initial data $f_0$ finite almost everywhere, the equation
\[
(\partial_t+v\cdot\nabla_x)u+cu=H,\qquad u(0)=f_0,
\]
has a unique solution in the class of functions that are locally absolutely continuous along almost every characteristic, with the prescribed initial value there. It is given by
\begin{align}
\mathcal T_c[f_0,H](t,y+tv,v)
={}&e^{-\int_0^t c(\sigma,y+\sigma v,v)\,d\sigma}f_0(y,v)\notag\\
&+\int_0^t e^{-\int_\tau^t c(\sigma,y+\sigma v,v)\,d\sigma}
 H(\tau,y+\tau v,v)\,d\tau.\label{damped}
\end{align}
Moreover,
\[
0\le \mathcal T_c[f_0,H](t)\le U(t)f_0+WH(t).
\]
If $0\le f_0\le \widetilde f_0$, $0\le H\le\widetilde H$, and
$0\le\widetilde c\le c$, with both pairs of coefficients and sources satisfying the above bounds, then
\[
\mathcal T_c[f_0,H](t)\le
\mathcal T_{\widetilde c}[\widetilde f_0,\widetilde H](t).
\]
All these characteristic assertions hold on a common full-measure set for any countable family of such data, coefficients and sources.
\end{lem}

\begin{proof}
By \eqref{sources},
\begin{align*}
Q^+(f_+,f_+),\ Q^-(f_+,f_+)&\in N_2,\\
L(f_+)&\in L_t^{q_2}L_x^{r_2}L_v^{b_*}.
\end{align*}
For $H\in L_t^{q_H} L_x^{r_H} L_v^{p_H}$ with $1\le q_H,r_H,p_H\le\infty$, successive applications of H\"older in $v$, $x$, and $t$ give
\begin{align*}
&\int_0^T\int_{B_x}\int_{B_v}|H(t,x,v)|\,dv\,dx\,dt\\
&\quad\le |B_v|^{1/p_H'}\int_0^T\int_{B_x}
       \|H(t,x,\cdot)\|_{L_v^{p_H}}\,dx\,dt\\
&\quad\le |B_v|^{1/p_H'}|B_x|^{1/r_H'}
       \int_0^T\|H(t)\|_{L_x^{r_H} L_v^{p_H}}\,dt\\
&\quad\le T^{1/q_H'}|B_x|^{1/r_H'}|B_v|^{1/p_H'}
       \|H\|_{L_t^{q_H} L_x^{r_H} L_v^{p_H}}.
\end{align*}
Hence each upper majorant
\[
A\in\{L(f_+),Q^+(f_+,f_+),Q^-(f_+,f_+)\}
\]
belongs to $L^1$ on every bounded time and phase-space box. Since
\[
|y+tv|\le R_y+TR_v\qquad
(0\le t\le T,\ |y|\le R_y,\ |v|\le R_v),
\]
the change of variables $x=y+tv$, with Jacobian one, gives
\begin{align*}
&\int_{B_{R_y}}\int_{B_{R_v}}\int_0^T |A(t,y+tv,v)|\,dt\,dv\,dy\\
&\qquad\le \int_0^T\int_{B_{R_y+TR_v}}\int_{B_{R_v}}
 |A(t,x,v)|\,dv\,dx\,dt<\infty.
\end{align*}
By Tonelli's theorem and exhaustion by integer radii and integer $T$,
\[
\int_0^T |A(t,y+tv,v)|\,dt<\infty
\]
for almost every $(y,v)$, simultaneously for the three majorants and every finite $T$.
The measure-preserving characteristic change of variables also transfers the assumed almost everywhere bounds on $c,H$ to almost every characteristic. Since both collision terms are integrable there on every bounded time interval, the enlarged source bound gives the same local integrability for $H$ (and also $H\in N_2$). Thus, along such a characteristic, setting
\[
a(t)=c(t,y+tv,v),\qquad b(t)=H(t,y+tv,v),\qquad
C(t)=\int_0^t a(\sigma)\,d\sigma,
\]
we have
\[
a,b\in L^1(0,T),\qquad C\in AC([0,T]),\qquad
0\le C(t)\le\int_0^T a(\sigma)\,d\sigma<\infty.
\]
Here $AC([0,T])$ denotes the space of absolutely continuous functions. Writing $\bar u(t)=u(t,y+tv,v)$, the characteristic equation becomes
\[
\bar u'(t)+a(t)\bar u(t)=b(t),\qquad \bar u(0)=f_0(y,v).
\]
The product rule for absolutely continuous functions gives
\[
(e^{C(t)}\bar u(t))'=e^{C(t)}b(t)\quad\text{a.e.}
\]
Integrating yields
\begin{align*}
e^{C(t)}\bar u(t)&=f_0(y,v)+\int_0^t e^{C(\tau)}b(\tau)\,d\tau,\\
\bar u(t)&=e^{-C(t)}f_0(y,v)
 +\int_0^t e^{C(\tau)-C(t)}b(\tau)\,d\tau,
\end{align*}
which is exactly \eqref{damped}. Since $C$ is absolutely continuous and bounded on $[0,T]$ and $b\in L^1(0,T)$, this formula defines an absolutely continuous function there. Conversely, differentiation recovers the characteristic equation and the initial condition. If $\bar u_1,\bar u_2$ have the same data, then
\[
(e^{C(t)}(\bar u_1-\bar u_2)(t))'=0,\qquad
(\bar u_1-\bar u_2)(0)=0,
\]
so $\bar u_1=\bar u_2$.

For $0\le\tau\le t$, the nonnegativity of $c$ gives
\[
0< e^{-\int_\tau^t c(\sigma,y+\sigma v,v)\,d\sigma}\le1.
\]
Substitution in \eqref{damped} implies
\begin{align*}
0\le \mathcal T_c[f_0,H](t,y+tv,v)
&\le f_0(y,v)+\int_0^t H(\tau,y+\tau v,v)\,d\tau\\
&=(U(t)f_0+WH(t))(y+tv,v).
\end{align*}
Likewise, if $\widetilde c\le c$, then
\[
e^{-\int_\tau^t c(\sigma,y+\sigma v,v)\,d\sigma}
\le e^{-\int_\tau^t \widetilde c(\sigma,y+\sigma v,v)\,d\sigma}.
\]
Together with $0\le f_0\le\widetilde f_0$ and $0\le H\le\widetilde H$, the formula \eqref{damped} yields the asserted comparison. Intersecting the full-measure sets for countably many choices of the data, coefficients and sources gives the last assertion.
\end{proof}

We now apply the Kaniel--Shinbrot iteration to construct a solution to the full Boltzmann equation. Set $g_0=f_+$, $h_0=0$ and define
\[
g_{n+1}=\mathcal T_{L(h_n)}[f_0,Q^+(g_n,g_n)],\qquad
h_{n+1}=\mathcal T_{L(g_n)}[f_0,Q^+(h_n,h_n)].
\]
At the first step, $g_1=f_+$ by the gain-only equation and $0\le h_1\le U(t)f_0\le f_+$. Suppose $0\le h_{n-1}\le h_n\le g_n\le g_{n-1}\le f_+$. Then:
\begin{itemize}
\item[] $Q^+(g_n,g_n)\le Q^+(g_{n-1},g_{n-1})$ and $L(h_n)\ge L(h_{n-1})$, so $g_{n+1}\le g_n$.
\item[] $Q^+(h_n,h_n)\ge Q^+(h_{n-1},h_{n-1})$ and $L(g_n)\le L(g_{n-1})$, so $h_{n+1}\ge h_n$.
\item[] $Q^+(h_n,h_n)\le Q^+(g_n,g_n)$ and $L(g_n)\ge L(h_n)$, so $h_{n+1}\le g_{n+1}$.
\end{itemize}
This proves by induction
\begin{equation}
0\le h_n\le h_{n+1}\le g_{n+1}\le g_n\le f_+.\label{ordering}
\end{equation}
At every step the coefficient and source are bounded by $L(f_+)$ and $Q^+(f_+,f_+)$ respectively, which justifies the characteristic formula and its comparisons. Products of an iterate and a frequency are bounded by $f_+L(f_+)$, hence lie in $N_2$.

\paragraph{Passage to the limit.} Define $g=\lim_n g_n$ and $h=\lim_n h_n$ almost everywhere. They satisfy $0\le h\le g\le f_+$. For almost every $(t,x,v)$,
\begin{align*}
Q^+(g_n,g_n)&\downarrow Q^+(g,g),& Q^+(h_n,h_n)&\uparrow Q^+(h,h),\\
L(g_n)&\downarrow L(g),& L(h_n)&\uparrow L(h).
\end{align*}
For increasing sequences use monotone convergence; for decreasing sequences use dominated convergence by the finite upper collision integrals. Null sets in phase space do not affect the collision integrals almost everywhere. Write the hemisphere restriction as $\mathbf1_{\{(v-v_*)\cdot\omega\geq0\}}$ in an integral over $S^2$, extending $b$ by zero to negative arguments. For each fixed $\omega$, the map $(v,v_*)\mapsto(v',v_*')$ fixes the center of mass and reflects the relative velocity across $\omega^\perp$. Its absolute Jacobian is one. Fubini therefore gives the asserted almost everywhere convergence at both postcollisional velocities. These convergence statements carry over to characteristic coordinates. The coefficient integrals converge by dominated convergence on every finite time interval, and the exponential factors in \eqref{damped} are bounded by one. For example, on almost every characteristic, dominated convergence gives, for every finite $T$,
\begin{align*}
&\int_0^T \big|L(h_n)(\sigma,y+\sigma v,v)-L(h)(\sigma,y+\sigma v,v)\big|\,d\sigma\to0,\\
&\int_0^T \big|Q^+(g_n,g_n)(\sigma,y+\sigma v,v)
 -Q^+(g,g)(\sigma,y+\sigma v,v)\big|\,d\sigma\to0.
\end{align*}
For $0\le\tau\le t\le T$, the elementary estimate $|e^{-A}-e^{-B}|\le |A-B|$ for $A,B\ge0$ gives
\begin{align*}
&\left|e^{-\int_\tau^t L(h_n)(\sigma,y+\sigma v,v)\,d\sigma}
 -e^{-\int_\tau^t L(h)(\sigma,y+\sigma v,v)\,d\sigma}\right|\\
&\qquad\le\int_0^T \big|L(h_n)(\sigma,y+\sigma v,v)-L(h)(\sigma,y+\sigma v,v)\big|\,d\sigma.
\end{align*}
Hence the difference of the corresponding source integrals is bounded uniformly for $t\le T$ by
\begin{align*}
&\int_0^T \big|Q^+(g_n,g_n)(\sigma,y+\sigma v,v)
 -Q^+(g,g)(\sigma,y+\sigma v,v)\big|\,d\sigma\\
&\quad+\left(\int_0^T \big|L(h_n)(\sigma,y+\sigma v,v)-L(h)(\sigma,y+\sigma v,v)\big|\,d\sigma\right)\\
&\qquad\qquad\times\int_0^T Q^+(g,g)(\sigma,y+\sigma v,v)\,d\sigma.
\end{align*}
The difference between the initial-data terms is bounded by
\[
f_0(y,v)\int_0^T \big|L(h_n)(\sigma,y+\sigma v,v)-L(h)(\sigma,y+\sigma v,v)\big|\,d\sigma.
\]
All these bounds tend to zero. For the lower sequence, the same estimates apply with $L(h_n),L(h)$ replaced by $L(g_n),L(g)$ and $Q^+(g_n,g_n),Q^+(g,g)$ replaced by $Q^+(h_n,h_n),Q^+(h,h)$, respectively, along the characteristic. Consequently, both damped formulas converge uniformly on bounded time intervals along almost every characteristic, and the limiting formulas hold for all finite times. They imply
\begin{align*}
(\partial_t+v\cdot\nabla_x)g+gL(h)&=Q^+(g,g),\\
(\partial_t+v\cdot\nabla_x)h+hL(g)&=Q^+(h,h),\qquad g(0)=h(0)=f_0.
\end{align*}
All collision products belong to $N_2$ by domination; integrating these equations along characteristics gives the ordinary mild formulas. Lemma \ref{profiles} gives continuous $L^{a_2}_{x,v}$ profiles, hence continuous $L^{a_2}_{x,v}$ solutions.

It remains to show that $g=h$. Put $w=g-h\ge0$. Subtract the two equations and use
\begin{align*}
Q^+(g,g)-Q^+(h,h)&=Q^+(g,w)+Q^+(w,h),\\
gL(h)-hL(g)&=wL(h)-hL(w).
\end{align*}
It follows that
\[
(\partial_t+v\cdot\nabla_x)w+wL(h)=Q^+(g,w)+Q^+(w,h)+hL(w),\qquad w(0)=0.
\]
The right-hand side is nonnegative. Write it as $H_w$, observe that $0\leq w\leq g\leq f_+$ gives
  $$0\leq H_w\leq 2Q^+(f_+,f_+)+Q^-(f_+,f_+).$$
Since $0\le L(h)\le L(f_+)$ and the source bound in Lemma~\ref{characteristic-damped} holds with $C_H=2$, we may apply the damped formula with coefficient $L(h)$ and zero initial datum. Explicitly,
\[
w(t,y+tv,v)=\int_0^t e^{-\int_\tau^t L(h)(\sigma,y+\sigma v,v)d\sigma}
H_w(\tau,y+\tau v,v)\,d\tau.
\]
The exponential lies in $[0,1]$. Since $g,h\le f_+$ and $w\ge0$, positivity of the kernel gives, separately,
\begin{align*}
Q^+(g,w)&\le Q^+(f_+,w),\\
Q^+(w,h)&\le Q^+(w,f_+),\\
hL(w)&\le f_+L(w)=Q^-(f_+,w).
\end{align*}
Inserting these three inequalities yields
\[
0\le w\le W\big[Q^+(f_+,w)+Q^+(w,f_+)+Q^-(f_+,w)\big].
\]
Since $0\le w\le f_+$, its $\E_2$ norm is finite. Applying $\|w\|_{\E_2}\leq \|f_+\|_{\E_2}$, \eqref{energy2} with zero initial data, and \eqref{auxbound}, we find
\begin{align*}
\left\|w\right\|_{\E_2}&\le CK_{s,\kappa}\left\|f_+\right\|_{\D}\left\|w\right\|_{X_2}\\
&\le C_4\delta\left\|w\right\|_{\E_2}.
\end{align*}
Choosing $C_4\varepsilon\le1/2$ (recall $\delta\leq \varepsilon$ ), we conclude that $w=0$.
Consequently, $f=g=h$ is a nonnegative solution of the full Boltzmann equation satisfying $0\le f\le f_+$. Hence
\[
\left\|f\right\|_X+\left\|f\right\|_{\D}+\left\|f\right\|_{L_t^\infty L^a_{x,v}}\le C\delta,\qquad
\left\|f\right\|_{\E_2}\le CM.
\]
Here we used $\left\|f_+\right\|_X+\left\|f_+\right\|_{L_t^\infty L^a_{x,v}}\le\left\|f_+\right\|_{\Sspace}$ and 
each norm of $f$ is less than $f_+$. The same argument cannot be used with $\J_t^\kappa f$ in place of $f$, because a Bessel potential of positive order does not preserve pointwise ordering. All choices of the smallness threshold so far depend only on the fixed tuple and kernel.

\subsection{Uniqueness and stability}\label{uniqueness-section}
Let $f,h$ be nonnegative mild solutions with finite $\D$ and $\E_2$ norms, and let $w=f-h$. The collision terms are in $N_2$ by \eqref{auxbound}; $L(f),L(h)$ are locally integrable along almost every characteristic by \eqref{frequency} and Fubini. Thus the mild solutions have absolutely continuous representatives along almost every characteristic and continuous $L^{a_2}_{x,v}$ representatives in time. Subtracting the equations gives
\begin{align*}
Q^+(f,f)-Q^+(h,h)&=Q^+(f,w)+Q^+(w,h),\\
fL(f)-hL(h)&=wL(f)+hL(w).
\end{align*}
Consequently,
\[
(\partial_t+v\cdot\nabla_x)w+wL(f)
=Q^+(f,w)+Q^+(w,h)-Q^-(h,w).
\]
Fix $I=[t_0,t_1)$. Since $L(f)\ge0$, its integrating factor is at most one. Positivity of the collision kernel implies $|Q^+(f,w)|\le Q^+(f,|w|)$, $|Q^+(w,h)|\le Q^+(|w|,h)$, and $|Q^-(h,w)|\le Q^-(h,|w|)$. Taking absolute values in the characteristic formula gives
\[
|w(t)|\le U(t-t_0)|w(t_0)|+W_{t_0}\big[Q^+(f,|w|)+Q^+(|w|,h)+Q^-(h,|w|)\big](t).
\]
The formula holds with initial trace at $t_0$: the profile integrals are continuous in $L^{a_2}_{x,v}$ and agree almost everywhere with the characteristic integrals as in Lemma \ref{profiles}. By \eqref{energy-local} and \eqref{auxbound},
\begin{equation}
\begin{split}
\left\|w\right\|_{\E_2(I)}\le {}&C\left\|w(t_0)\right\|_{L^{a_2}_{x,v}}\\
&+CK_{s,\kappa}\big(\left\|f\right\|_{\D(I)}+\left\|h\right\|_{\D(I)}\big)\left\|w\right\|_{X_2(I)}.
\end{split}\label{differenceestimate}
\end{equation}
For clarity, the three forcing norms in this application of \eqref{auxbound} satisfy
\begin{align*}
\left\|Q^+(f,|w|)\right\|_{N_2(I)}&\le CK_{s,\kappa}\left\|f\right\|_{\D(I)}\left\|w\right\|_{X_2(I)},\\
\left\|Q^+(|w|,h)\right\|_{N_2(I)}&\le CK_{s,\kappa}\left\|h\right\|_{\D(I)}\left\|w\right\|_{X_2(I)},\\
\left\|Q^-(h,|w|)\right\|_{N_2(I)}&\le CK_{s,\kappa}\left\|h\right\|_{\D(I)}\left\|w\right\|_{X_2(I)}.
\end{align*}
The second line uses the reversed gain estimate, not a symmetry assumption. The third line uses $\left\||w|\right\|_{X_2(I)}=\left\|w\right\|_{X_2(I)}$. In particular, the loss term is estimated in precisely the required order: the nonnegative factor $h$ is controlled in $\D$, and the unknown difference is controlled in $X_2$.

\paragraph{Uniqueness without a global smallness assumption in the solution class.}
Suppose $f(0)=h(0)$. Define the nonnegative integrable function
\[
A(t)=\left\|\lambda(t)^\kappa f(t)\right\|_{L_x^RL_v^p}^{q}
+\left\|\lambda(t)^\kappa h(t)\right\|_{L_x^RL_v^p}^{q}.
\]
Since $q<\infty$ and both $\D$ norms are finite, $A\in L^1(0,\infty)$. Choose $\eta_0>0$ with $2CK_{s,\kappa}\eta_0^{1/q}\le1/2$. Partition $[0,\infty)$ into finitely many consecutive intervals $I_j=[t_j,t_{j+1})$ on each of which $\int_{I_j}A(t)\,dt\le\eta_0$. To construct the partition explicitly, set $B(t)=\int_0^t A$, $B_\infty=\int_0^\infty A<\infty$. If $B_\infty\le\eta_0$ use one interval. Otherwise, for each positive integer $j$ with $j\eta_0<B_\infty$, choose $t_j$ satisfying $B(t_j)=j\eta_0$ by continuity and monotonicity of $B$. The times can be chosen increasing; only finitely many such integers exist. Set $t_0=0$ and append $t_{J+1}=\infty$ after the last chosen time. Each finite interval has integral $\eta_0$ and the last has integral at most $\eta_0$. Therefore
\[
\left\|f\right\|_{\D(I_j)}+\left\|h\right\|_{\D(I_j)}\le2\left(\int_{I_j}A\right)^{1/q}\le2\eta_0^{1/q}.
\] On each interval, the coefficient of $\left\|w\right\|_{X_2(I_j)}$ in \eqref{differenceestimate} is at most $1/2$. As $\left\|w\right\|_{X_2(I_j)}\le\left\|w\right\|_{\E_2(I_j)}$, absorption yields
\[
\left\|w\right\|_{\E_2(I_j)}\le2C\left\|w(t_j)\right\|_{L^{a_2}_{x,v}}.
\]
For $j=0$, the initial difference vanishes. Hence $w=0$ on the first interval; continuity in $L^{a_2}_{x,v}$ implies $w(t_1)=0$. Induction proves $w=0$ on the entire half-line. This proves uniqueness in the stated class, not merely uniqueness within a small ball.

\paragraph{Global stability for the small-data solutions.}
For two solutions $f,\tilde f$ constructed above, with initial smallness parameters at most $\varepsilon$, \eqref{bounds} gives $\left\|f\right\|_{\D}+\left\|\tilde f\right\|_{\D}\le 2C_5\varepsilon$. Apply \eqref{differenceestimate} on the half-line and take $2CK_{s,\kappa} C_5\varepsilon\le1/2$. This gives
\[
\left\|f-\tilde f\right\|_{\E_2}\le C\left\|f_0-\tilde f_0\right\|_{L^{a_2}_{x,v}}.
\]
The constant is independent of the auxiliary norms of the two initial data. This argument does not assert Lipschitz stability in the directional Sobolev norm for the full solution.

\subsection{Continuity, scattering, and continuous dependence}\label{continuity-section}
For the full solution, set $F=Q^+(f,f)-Q^-(f,f)$. The bound \eqref{bounds} and \eqref{auxbound} imply
\[
\left\|F\right\|_{N_2}\le CK_{s,\kappa}\left\|f\right\|_{\D}\left\|f\right\|_{X_2}\le C\delta M.
\]
The transport profile $P(t)=U(-t)f(t)$ satisfies
\[
P(t)=f_0+\int_0^t U(-\tau)F(\tau)\,d\tau.
\]
By Lemma \ref{profiles}, $P\in C([0,\infty);L^{a_2}_{x,v})$ and
\begin{gather*}
f_\infty^{(2)}=f_0+\int_0^\infty U(-\tau)F(\tau)\,d\tau
\quad\text{in }L^{a_2}_{x,v},\\
\left\|P(t)-f_\infty^{(2)}\right\|_{L^{a_2}_{x,v}}
 \le C\left\|\mathbf1_{[t,\infty)}F\right\|_{N_2}\to0.
\end{gather*}
Here the improper integral is defined by the energy estimate, and does not require $F\in L^1_tL^{a_2}_{x,v}$. Since $U(t)$ is a strongly continuous group of isometries on $L^{a_2}_{x,v}$, $f(t)=U(t)P(t)$ is continuous in that space.

\begin{lem}[Domination with a varying majorant]\label{dom}
Let $1\le A,D<\infty$. Suppose $0\le v_n\le V_n$, $V_n\to V$ in $L^A$ and $v_n\to v$ in $L^D$ on the same measure space. Then $0\le v\le V$ almost everywhere, $v\in L^A$ and $v_n\to v$ in $L^A$.
\end{lem}
\begin{proof}
Every subsequence admits a further subsequence along which both sequences converge almost everywhere. This gives $0\le v\le V$ and hence $v\in L^A$. Let $k_n=\min(v_n,V)$. Then
\[
0\le v_n-k_n=(v_n-V)_+\le |V_n-V|,
\qquad |k_n-v|\le |v_n-v|,\qquad |k_n-v|\le V.
\]
Along the further subsequence, dominated convergence applied to $|k_n-v|^A\le V^A$ gives $\left\|k_n-v\right\|_{L^A}\to0$. The triangle inequality and convergence of $V_n$ give $\left\|v_n-v\right\|_{L^A}\to0$ on that subsequence. Since every subsequence admits a further subsequence with this property, the whole sequence converges in $L^A$.
\end{proof}

\paragraph{Continuity in the primary Lebesgue space.}
The domination $0\le f(t)\le f_+(t)$ initially holds almost everywhere in time. It extends to every time for the continuous $L^{a_2}_{x,v}$ representatives: approximate any fixed time by a sequence of times in the full-measure set and pass to an almost everywhere convergent subsequence in phase space. Let $t_n\to t_0$. Then
\[
0\le f(t_n)\le f_+(t_n),\qquad
f(t_n)\to f(t_0)\text{ in }L^{a_2}_{x,v},\qquad
f_+(t_n)\to f_+(t_0)\text{ in }L^a_{x,v}.
\]
Apply Lemma~\ref{dom} with $(A,D)=(a,a_2)$. We get $f(t_n)\to f(t_0)$ in $L^a_{x,v}$, and hence
\[f\in C([0,\infty);L^a_{x,v}\cap L^{a_2}_{x,v}).\] In particular the initial condition holds in both spaces. The essential-supremum bounds in \eqref{bounds} also hold at every time for these representatives.

\paragraph{Scattering in the primary Lebesgue space.}
The transport map is positivity preserving, so
\[
0\le P(t)=U(-t)f(t)\le U(-t)f_+(t)=P_+(t).
\]
We have proved $P(t)\to f_\infty^{(2)}$ in $L^{a_2}_{x,v}$ and $P_+(t)\to P_{+,\infty}$ in $L^a_{x,v}$. Apply Lemma \ref{dom} to any sequence $t_n\to\infty$. It gives $0\le f_\infty^{(2)}\le P_{+,\infty}$ and shows that $f_\infty^{(2)}$ belongs to $L^a_{x,v}$ and that $P(t_n)\to f_\infty^{(2)}$ in $L^a_{x,v}$. Since the sequence was arbitrary, the full limit holds. With $f_\infty=f_\infty^{(2)}$, this is
\[
\left\|U(-t)f(t)-f_\infty\right\|_{L^a_{x,v}}
+\left\|U(-t)f(t)-f_\infty\right\|_{L^{a_2}_{x,v}}\longrightarrow0.
\]
Equivalently $f(t)-U(t)f_\infty\to0$ in both norms, by the isometry property. This proof requires no $N$ estimate for $\J_t^\kappa Q^-(f,f)$.

\paragraph{Continuous dependence in the primary Lebesgue space, uniformly in time.}
Let $f_{0,n}$ and $f_0$ belong to the same small ball, and assume
\[
\left\|\J_0^\kappa(f_{0,n}-f_0)\right\|_{L^a_{x,v}}+\left\|f_{0,n}-f_0\right\|_{L^{a_2}_{x,v}}\longrightarrow0.
\]
Denote their full solutions by $f_n,f$ and their gain-only upper solutions by $f_{+,n},f_+$. Subtract the two gain-only fixed point equations and apply \eqref{linearS} and \eqref{bilinear} to get
\begin{align*}
\left\|f_{+,n}-f_+\right\|_{\Sspace}\le{}&C_0\left\|\J_0^\kappa(f_{0,n}-f_0)\right\|_{L^a_{x,v}}\\
&+C_1(\left\|f_{+,n}\right\|_{\Sspace}+\left\|f_+\right\|_{\Sspace})\left\|f_{+,n}-f_+\right\|_{\Sspace}.
\end{align*}
The coefficient in the second line is at most $1/2$ by the common smallness condition in Section~\ref{gain-only-section}. Hence the gain-only solutions converge in $\Sspace$, and in particular
\[
\sup_{t\ge0}\left\|U(-t)(f_{+,n}(t)-f_+(t))\right\|_{L^a_{x,v}}\longrightarrow0.
\]
On the other hand, \eqref{lip} gives
\[
\sup_{t\ge0}\left\|U(-t)(f_n(t)-f(t))\right\|_{L^{a_2}_{x,v}}\longrightarrow0.
\]
Write $P_n(t)=U(-t)f_n(t)$ and $P_{+,n}(t)=U(-t)f_{+,n}(t)$. We explain why pointwise-in-time continuous dependence is not sufficient for the desired uniform estimate. The times at which the difference is large may depend on $n$ and may tend to infinity. The scattering of the upper solution provides the additional compactness needed to control such times. The range $\{P_+(t):t\ge0\}$ is relatively compact in $L^a_{x,v}$: on any compact time interval this follows by continuity, and for large time the range is arbitrarily close to the single limit $P_{+,\infty}$. Equivalently, every sequence of times has a subsequence along which $P_+$ converges in $L^a_{x,v}$, by considering bounded times or times diverging to infinity.

Suppose that uniform convergence of $P_n$ to $P$ in $L^a_{x,v}$ fails. Passing to a subsequence, we obtain $\beta>0$ and times $t_n\ge0$ such that
\[
\left\|P_n(t_n)-P(t_n)\right\|_{L^a_{x,v}}\ge\beta.
\]
By relative compactness, take a further subsequence with $P_+(t_n)\to V$ in $L^a_{x,v}$. The uniform upper-profile convergence then gives $P_{+,n}(t_n)\to V$ in $L^a_{x,v}$ as well. Define
\[
v_n=|P_n(t_n)-P(t_n)|,\qquad V_n=P_{+,n}(t_n)+P_+(t_n).
\]
Positivity and domination give $0\le v_n\le V_n$, while $V_n\to2V$ in $L^a_{x,v}$ and $v_n\to0$ in $L^{a_2}_{x,v}$. To make this application of the domination lemma explicit, let $k_n=\min(v_n,2V)$. Then
\[
0\le v_n-k_n\le |V_n-2V|,\qquad 0\le k_n\le 2V,\qquad k_n\le v_n.
\]
Since $v_n\to0$ in $L^{a_2}_{x,v}$, every subsequence has a further subsequence converging almost everywhere to zero. Dominated convergence along that subsequence, with dominating function $(2V)^a\in L^1$, yields $\left\|k_n\right\|_{L^a_{x,v}}\to0$. The subsequence criterion gives the same for the whole sequence. Finally
\[
\left\|v_n\right\|_{L^a_{x,v}}\le\left\|V_n-2V\right\|_{L^a_{x,v}}+\left\|k_n\right\|_{L^a_{x,v}}\longrightarrow0,
\]
contradicting the lower bound $\beta$. We conclude that
\[
\sup_{t\ge0}\left\|f_n(t)-f(t)\right\|_{L^a_{x,v}}
=\sup_{t\ge0}\left\|P_n(t)-P(t)\right\|_{L^a_{x,v}}\longrightarrow0.
\]
This establishes continuity of the full solution map into $L_t^\infty L^a_{x,v}$ for the stated initial norm. The argument gives continuity, rather than a quantitative Lipschitz estimate in this primary space. Together with \eqref{bounds}--\eqref{lip}, uniqueness and the $N_2$ collision bounds, it proves Theorem~\ref{main}. All smallness restrictions were imposed on $\delta$ alone, and the constants depend only on the fixed exponent tuple and kernel.


\subsection{A counterexample to uniform estimates for the unshifted transported derivative}\label{ce-section}

We show why the shift from $t$ to $1+t$ in the definition~\eqref{J} of $\J_t^\kappa$ is needed in the uniform estimates~\eqref{transportedgain} and~\eqref{transportedSob} of Lemma~\ref{shear}. With the notation of~\eqref{mixed-derivative}, we consider the homogeneous derivative of the same order $\kappa$,
\[
 \widehat{D_{v+tx}^\kappa f}(\xi,\eta)
 =|\eta+t\xi|^\kappa\widehat f(\xi,\eta).
\]

\begin{prop}\label{ce-prop}
We use the exponents in Lemma~\ref{admissible} and $R$ in~\eqref{auxq}. Neither of the estimates
\begin{align}
 \|f(t)\|_{L_x^RL_v^p}
 &\le C(1+t)^{-\kappa}\|D_{v+tx}^\kappa f(t)\|_{L_x^rL_v^p},\label{ce-Sob}\\
 \|D_{v+tx}^\kappa Q^+(f,f)\|_{L_x^{\widetilde r'}L_v^{\widetilde p'}}
 &\le C(1+t)^{-\kappa}\|D_{v+tx}^\kappa f(t)\|_{L_x^rL_v^p}^2\label{ce-gain}
\end{align}
holds with a constant $C$ independent of $t\in(0,1]$ and $f(t)\in\mathcal S(\R^6)$, even for nonnegative functions. For~\eqref{ce-gain} we assume that the collision kernel is nonzero on a set of positive measure.

Indeed, choose $\phi(y)=e^{-|y|^2}$ and $\psi(w)=e^{-|w|^2}$, and for $t>0$ set
\begin{equation}\label{ce-family}
 f(t,x,v)=t^{-3/r}\phi(x/t)\psi(v-x/t).
\end{equation}
Then
\begin{align}
 \|D_{v+tx}^\kappa f(t)\|_{L_x^rL_v^p}
 &=\|D_y^\kappa\phi\|_{L_y^r}\|\psi\|_{L_w^p},\label{ce-input}\\
 \|f(t)\|_{L_x^RL_v^p}
 &=t^{-\kappa}\|\phi\|_{L_y^R}\|\psi\|_{L_w^p},\label{ce-Sob-power}\\
 \|D_{v+tx}^\kappa Q^+(f,f)\|_{L_x^{\widetilde r'}L_v^{\widetilde p'}}
 &=c_{\phi,\psi}t^{-\kappa},\label{ce-gain-power}
\end{align}
where $D_y^\kappa=(-\Delta_y)^{\kappa/2}$ and
\[
 c_{\phi,\psi}=\|D_y^\kappa(\phi^2)\|_{L_y^{\widetilde r'}}
 \|Q^+(\psi,\psi)\|_{L_w^{\widetilde p'}}>0.
\]
\end{prop}

\begin{proof}
For fixed $t>0$, consider the shear--dilation operator $T_\lambda$ in the proof of Lemma~\ref{shear}, now with $\lambda=t$ instead of $\lambda=1+t$, i.e.,
\[
 y=x/t,\qquad w=v-x/t,\qquad T_t h(t,y,w)=h(t,ty,w+y).
\]
Then the chain rule and the corresponding Fourier multiplier identity give
\begin{gather*}
 \partial_{y_j}T_t h=T_t(\partial_{v_j}+t\partial_{x_j})h,\qquad
 D_y^\kappa T_t h=T_t D_{v+tx}^\kappa h,\\
 \|T_t h\|_{L_y^AL_w^P}=t^{-3/A}\|h\|_{L_x^AL_v^P}.
\end{gather*}
For the nonnegative Schwartz family~\eqref{ce-family}, we have
\begin{align*}
 T_t f(t,y,w)&=t^{-3/r}\phi(y)\psi(w),\\
 T_t D_{v+tx}^\kappa f(t,y,w)&=t^{-3/r}(D_y^\kappa\phi)(y)\psi(w).
\end{align*}
Consequently,
\begin{align*}
 \|D_{v+tx}^\kappa f(t)\|_{L_x^rL_v^p}
 &=\|D_y^\kappa\phi\|_{L_y^r}\|\psi\|_{L_w^p},\\
 \|f(t)\|_{L_x^RL_v^p}
 &=t^{3/R-3/r}\|\phi\|_{L_y^R}\|\psi\|_{L_w^p}.
\end{align*}
Since $1/R=1/r-\kappa/3$, this proves~\eqref{ce-input} and~\eqref{ce-Sob-power}.

Using the translation invariance of $Q^+$ in the velocity variable as in Lemma~\ref{shear},
\begin{align*}
 Q^+(f,f)(t,x,v)
 &=t^{-6/r}\phi(x/t)^2Q^+(\psi,\psi)(v-x/t),\\
 T_t Q^+(f,f)(t,y,w)
 &=t^{-6/r}\phi(y)^2Q^+(\psi,\psi)(w),\\
 T_t D_{v+tx}^\kappa Q^+(f,f)(t,y,w)
 &=t^{-6/r}D_y^\kappa(\phi^2)(y)Q^+(\psi,\psi)(w).
\end{align*}
Hence, by~\eqref{dualmain},
\begin{align*}
 \|D_{v+tx}^\kappa Q^+(f,f)\|_{L_x^{\widetilde r'}L_v^{\widetilde p'}}
 &=t^{3/\widetilde r'-6/r}
   \|D_y^\kappa(\phi^2)\|_{L_y^{\widetilde r'}}
   \|Q^+(\psi,\psi)\|_{L_w^{\widetilde p'}}\\
 &=c_{\phi,\psi}t^{-\kappa},
 \qquad \frac{1}{\widetilde r'}=\frac2r-\frac\kappa3.
\end{align*}
The fractional derivatives of the Gaussian functions have finite and strictly positive norms. By~\eqref{velocitygain} and $2/p=(2-s)/3+1/\widetilde p'$, the velocity norm in $c_{\phi,\psi}$ is finite; it is positive for a nontrivial nonnegative kernel.

Finally,~\eqref{ce-Sob} and~\eqref{ce-gain}, applied to~\eqref{ce-family}, would each imply
\[
 \left(\frac{1+t}{t}\right)^\kappa\le C',
 \qquad 0<t\le1,
\]
where $C'$ is independent of $t$. This is impossible as $t\downarrow0$.
\end{proof}

\begin{rem}\label{ce-rem}
At each fixed $t>0$, the homogeneous Sobolev inequality in $y$ and the same transformation $T_t$ give, for Schwartz functions,
\[
 \|f(t)\|_{L_x^RL_v^p}
 \le Ct^{3/R-3/r}\|D_{v+tx}^\kappa f(t)\|_{L_x^rL_v^p}
 =Ct^{-\kappa}\|D_{v+tx}^\kappa f(t)\|_{L_x^rL_v^p}.
\]
Thus~\eqref{ce-family} shows that the factor $t^{-\kappa}$ cannot be replaced by $(1+t)^{-\kappa}$ in a uniform estimate.

The same obstruction holds for the unshifted Bessel potential with Fourier symbol $(1+|\eta+t\xi|^2)^{\kappa/2}$. Indeed, writing $\langle D_{v+tx}\rangle^\kappa$ for this operator, we have
\[
 T_t\langle D_{v+tx}\rangle^\kappa h=\lr{\Delta_y}^\kappa T_t h,
\]
where $\lr{\Delta_y}$ is defined in Lemma~\ref{fractional}. For~\eqref{ce-family},
\begin{align*}
 \|\langle D_{v+tx}\rangle^\kappa f(t)\|_{L_x^rL_v^p}
 &=\|\lr{\Delta_y}^\kappa\phi\|_{L_y^r}\|\psi\|_{L_w^p},\\
 \|\langle D_{v+tx}\rangle^\kappa Q^+(f,f)\|_{L_x^{\widetilde r'}L_v^{\widetilde p'}}
 &=t^{-\kappa}\|\lr{\Delta_y}^\kappa(\phi^2)\|_{L_y^{\widetilde r'}}
   \|Q^+(\psi,\psi)\|_{L_w^{\widetilde p'}}.
\end{align*}
Hence neither~\eqref{ce-Sob} nor~\eqref{ce-gain} holds uniformly with this unshifted Bessel potential in place of $D_{v+tx}^\kappa$.
The obstruction is the vanishing spatial coefficient of $\nabla_v+t\nabla_x$ as $t\downarrow0$, rather than merely the vanishing of the homogeneous symbol on its characteristic plane at a fixed positive time. This explains the role of the shift from $t$ to $1+t$ in~\eqref{J} for the uniform estimates of Lemma~\ref{shear}.
\end{rem}

\section{Local well-posedness for $-3<\gamma<-1$}\label{local-proof}
In this section we prove Theorem~\ref{main-local}, using only the local exponents of Section~1, not the directional Bessel spaces used for the global result.
For a finite interval $I$, put
\[
\begin{aligned}
 X_s(I)&=L^{q_s}(I;L^{r_s}_xL^{p_s}_v),&
 X_c(I)&=L^{q_c}(I;L^{r_c}_xL^{p_c}_v),\\
 X_{\ell}(I)&=L^{q_{\ell}}(I;L^{r_{\ell}}_xL^{p_{\ell}}_v),&
 E_{\ell}(I)&=L^\infty(I;L^{m_*}_{x,v})\cap X_{\ell}(I),
\end{aligned}
\]
with the sum norm on $E_{\ell}$. 
\subsection{Strichartz and exponent verification}\label{loc3:sec:exp}
We use the nonendpoint homogeneous kinetic Strichartz estimates \cite{Ovc11,BBGL14}. For a triple $(q,r,p)$ with exponents strictly between one and infinity, a sufficient nonendpoint admissibility criterion is
\begin{equation}\label{loc3:eq:KT}
 1/p>1/r,\qquad 1/q=\tfrac32(1/p-1/r)<1/a,
 \qquad 1/a=\tfrac12(1/p+1/r).
\end{equation}
\subsubsection{Principal triples and the exact direct range}
For the same-triple quadratic estimate in $X_s$, velocity scaling and spatial H\"older force
\begin{equation}\label{loc3:eq:dual-principal}
 1/\widetilde p_s'=\frac{(2\alpha-1)k}{3},\quad
 1/\widetilde r_s'=2d,\quad
 1/\widetilde q_s=\tfrac{k}{2}(3-4\alpha).
\end{equation}
The output harmonic mean is $a_s$ and the dual harmonic mean is $a_s'$.
The output nonendpoint condition $1/q_s<1/a_s$ gives $\alpha<2/3$;
positivity of $1/q_s$ gives $\alpha>1/2$. All spatial and velocity reciprocals and their conjugates lie strictly in $(0,1)$ on this interval. For the dual triple the condition is
\[
 \tfrac{k}{2}(3-4\alpha)<1-k/6
 \quad\Longleftrightarrow\quad k(5-6\alpha)<3.
\]
Hence the exact open range for both nonendpoint homogeneous estimates is
\begin{equation}\label{loc3:eq:direct-range}
 \max\left\{\frac12,\frac56-\frac1{2k}\right\}<\alpha<\frac23.
\end{equation}
Outside it the forced dual triple is not nonendpoint admissible (at equality it is an endpoint when the excluded interval is nonempty). The retarded estimate follows from Proposition~\ref{Strichartz-est}; the identity $1/q_s+1/\widetilde q_s=3d<1$ also gives the usual strict time-exponent condition. This establishes exactness for the stated homogeneous-duality construction, not a necessity theorem for every possible inhomogeneous estimate.
Since $k<2$, the lower endpoint in \eqref{loc3:eq:direct-range} is strictly less than $7/12$ or equals $1/2$. In particular $\alpha_c$ in \eqref{loc3:eq:work} always lies in the direct range. Denote its forcing space by $Y_c=L^{\widetilde q_c'}_tL^{\widetilde r_c'}_xL^{\widetilde p_c'}_v$, with reciprocals as in \eqref{loc3:eq:dual-principal} at $\alpha_c$.

\subsubsection{Auxiliary triples for the entire principal interval}\label{loc3:sec:aux-exp}
Since $1/m_*>k/4$, we have $2k/3-2/m_*<2/(3m_*)$. Also $3d<1$, so $2d-2(1-1/m_*)/3<2/(3m_*)$. Thus \eqref{loc3:eq:aux-gap} is nonempty. Write $x=1/m_*+\chi/2$, $y=1/m_*-\chi/2$; then $x>k/3$ and
\[
 0<\chi<\frac{2}{3m_*}\leq\frac{7k}{36}<\frac{2k}{9}<2d_c\leq2d.
\]
For either $j=s,c$, put $d_j=1/r_j$ (with $d_s=d$), and define the auxiliary forcing triple and space
\begin{equation}\label{loc3:eq:dual-aux}
 1/\widetilde p_{\ell,j}'=x-d_j,\quad
 1/\widetilde r_{\ell,j}'=y+d_j,\quad
 1/\widetilde q_{\ell,j}=\tfrac32(2d_j-\chi),\qquad
 Y_{\ell,j}=L^{\widetilde q_{\ell,j}'}_tL^{\widetilde r_{\ell,j}'}_xL^{\widetilde p_{\ell,j}'}_v.
\end{equation}
The harmonic means are $m_*$ for the output and $m_*'$ for either dual. All reciprocals are strictly in $(0,1)$: $x<4/(3m_*)\leq7k/18<1$, $0<y<1/m_*$, $x-d_j>0$ and $y+d_j<1/m_*+k/6\leq11k/24<1$. Moreover
\[
 0<1/q_{\ell}=3\chi/2<1/m_*,\qquad
 0<1/\widetilde q_{\ell,j}=3d_j-3\chi/2<1-1/m_*.
\]
The latter follows from the lower bound in \eqref{loc3:eq:aux-gap} and $d_j\leq d$. Both auxiliary duals are therefore nonendpoint admissible, even if the principal dual at $\alpha$ is not. The sum of the two time reciprocals is $3d_j<1$. Notice also that $x>k/3$ and $\chi<2/(3m_*)$ imply $1/m_*>k/4$; this explains the strict upper endpoint $m_*<4/k$ for the present auxiliary method.

For each pair $(X_c,Y_c)$ or $(X_{\ell},Y_{\ell,j})$, write $(X,Y,a)=(X_c,Y_c,a_s)$ or $(X_{\ell},Y_{\ell,j},m_*)$ respectively. Proposition~\ref{Strichartz-est} and the dual homogeneous Strichartz estimates give, for $I=[t_0,t_1]$,
\begin{equation}\label{loc3:eq:linear}
 \norm{U(t-t_0)h+W_{t_0}F}_{L^\infty(I;L^a)}
 +\norm{U(t-t_0)h+W_{t_0}F}_{X(I)}
 \leq C\bigl(\norm{h}_{L^a}+\norm{F}_{Y(I)}\bigr),
\end{equation}
where $W_{t_0}F(t)=\int_{t_0}^t U(t-\tau)F(\tau)\,d\tau$. The constants are uniform in the finite interval $I$. We use $Y_c$ rather than an inadmissible $Y_s$ when constructing the gain-only solution.

\subsection{Bilinear and characteristic estimates}
For the principal gain estimate at $\alpha_c$ and each mixed gain estimate with principal triple $j=s,c$, the velocity scaling and spatial H\"older identities follow from \eqref{loc3:eq:dual-principal} and \eqref{loc3:eq:dual-aux}. The angular threshold for the former is $3d_c$ and for the latter is $3d_j$: in the mixed case $1/p_j-(x-d_j)=k/3-x<0$ and $x-(x-d_j)=d_j$. Since $3d_j\leq3d=(1-\alpha)k<k/2<1$, we may take $\nu=k/2$ in Proposition~\ref{P:Convolution}. Write $\Qm(f,g)=fL(g)$ with $L(g)=c_b(|\cdot|^\gamma*g)$, where $c_b=2\pi\int_0^1 b(z)\,dz$. The loss estimate follows from HLS:
\begin{equation}\label{loc3:eq:L}
 \norm{L(g)}_{L^Z_v}\leq C\norm{g}_{L^{p_{\ell}}_v},\qquad 1/Z=x-k/3>0.
\end{equation}
Here $1/p_j+1/Z=x-d_j=1/\widetilde p_{\ell,j}'$. The time identities are
\begin{equation}\label{loc3:eq:time}
 1/\widetilde q_c'-2/q_c
 =1/\widetilde q_{\ell,j}'-1/q_j-1/q_{\ell}=1-k/2=(-1-\gamma)/2>0.
\end{equation}
Consequently, on every finite interval $I$,
\begin{equation}\label{loc3:eq:B1}
 \norm{\Qp(f,g)}_{Y_c(I)}\leq C|I|^{(-1-\gamma)/2}\norm{f}_{X_c(I)}\norm{g}_{X_c(I)}.
\end{equation}
\begin{equation}\label{loc3:eq:B2}
 \begin{split}
 &\norm{\Qp(f,g)}_{Y_{\ell,j}(I)}+\norm{\Qp(g,f)}_{Y_{\ell,j}(I)}\\
 &\quad+\norm{\Qm(f,g)}_{Y_{\ell,j}(I)}\\
 &\qquad\leq C|I|^{(-1-\gamma)/2}\norm{f}_{X_j(I)}\norm{g}_{X_{\ell}(I)},\qquad j=s,c.
 \end{split}
\end{equation}
The order of the loss inputs is essential; we do not assert the analogous estimate for $Q^-(g,f)$.

\begin{lem}[Characteristic integral]\label{loc3:lem:char}
 Let $(Y,a)=(Y_c,a_s)$ or $(Y_{\ell,j},m_*)$ for $j=s,c$, and let $F\in Y(I_T)$. The profile $P_F(t)=\int_0^t U(-\tau)F(\tau)\,d\tau$ is defined by duality in $L^a$ and is continuous there. It agrees almost everywhere with the characteristic integral. Furthermore
\[
 \norm{P_F(t)-P_F(t')}_{L^a}\leq C\norm{\mathbf1_{[t\wedge t',t\vee t']}F}_{Y(I_T)}.
\]
\end{lem}
\begin{proof}
 Pair with $h\in L^{a'}$ and use the homogeneous dual Strichartz estimate for $U(\tau)h$. Absolute continuity of the finite time Lebesgue norm implies continuity. All the forcing exponents exceed one, so $F$ is locally integrable. On $[0,T]\times B_R\times B_R$, the shear $(x,v)\mapsto(x+\tau v,v)$ preserves measure and maps into $B_{(1+T)R}\times B_R$. Fubini gives a finite integral of $|F(\tau,x+\tau v,v)|$ for almost every $(x,v)$, locally and then globally by exhaustion. Testing with compactly supported smooth functions and changing variables identifies the dual and characteristic integrals. The same Fubini argument applies to any locally integrable nonnegative collision frequency, without requiring a Strichartz bound on its integral.
\end{proof}

\subsection{Construction of the gain-only upper solution}
Define $W F(t)=\int_0^t U(t-\tau)F(\tau)\,d\tau$. The map $Sg=U(t)f_0+W\Qp(g,g)$ satisfies
\begin{align*}
 \norm{Sg}_{X_c}&\leq C_0 M_s+C_1 T^{(-1-\gamma)/2}\norm{g}_{X_c}^2,\\
 \norm{Sg-Sh}_{X_c}&\leq C_1 T^{(-1-\gamma)/2}(\norm{g}_{X_c}+\norm{h}_{X_c})\norm{g-h}_{X_c}.
\end{align*}
 Take the ball of radius $2C_0M_s$ and choose $c$ in \eqref{loc3:eq:life} sufficiently small. Picard iteration starting from zero gives a nonnegative solution $f^+$ of the gain-only equation, with $\norm{f^+}_{X_c}\leq2C_0M_s$. In fact the iterates are increasing by positivity, though only convergence in $X_c$ is needed. Lemma~\ref{loc3:lem:char} and \eqref{loc3:eq:B1} give the $C(I_T;L^{a_s})$ bound and continuity. The same estimates for differences give Lipschitz dependence of the gain-only solution in $C(I_T;L^{a_s})\cap X_c$ on the principal data norm.

For the auxiliary estimate, denote the Picard iterates by $f^{(n)}$. From \eqref{loc3:eq:B2}, Lemma~\ref{loc3:lem:char} and the auxiliary Strichartz estimate,
\[
 \norm{f^{(n+1)}}_{E_{\ell}}\leq C_2\norm{f_0}_{L^{m_*}}
 +C_3 T^{(-1-\gamma)/2}\norm{f^{(n)}}_{X_c}\norm{f^{(n)}}_{X_{\ell}}.
\]
 Reducing $c$ using only the principal bound, we obtain a uniform $E_{\ell}$ bound. Fatou along a subsequence converging almost everywhere (or monotone convergence of iterates) yields $f^+\in X_{\ell}$ with the same bound. By \eqref{loc3:eq:B2} its gain forcing lies in $Y_{\ell,c}$; Lemma~\ref{loc3:lem:char} now gives $f^+\in C(I_T;L^{m_*})$ with
\begin{equation}\label{loc3:eq:majorant}
 \norm{f^+}_{L^\infty L^{a_s}}+\norm{f^+}_{X_c}\leq C M_s,
 \qquad \norm{f^+}_{E_{\ell}}\leq C\norm{f_0}_{L^{m_*}}.
\end{equation}
 We also have the principal bounds in the target space $X_s$. Indeed, put $\vartheta=(\alpha-1/2)/(\alpha_c-1/2)\in(0,1]$. Interpolation by H\"older in the mixed norms gives, for every measurable $u$,
\begin{equation}\label{loc3:eq:interp}
 \norm{u}_{X_s}\leq \norm{u}_{L^\infty L^{a_s}}^{1-\vartheta}\norm{u}_{X_c}^{\vartheta}.
\end{equation}
This follows by interpolating each reciprocal exponent between $(\infty,a_s,a_s)$ and $(q_c,r_c,p_c)$. Hence the bound and Lipschitz dependence of the gain-only solution also hold in $X_s$. The choice of $c$ can incorporate the constants for both mixed estimates in \eqref{loc3:eq:B2}.
 In particular its characteristic profile is nondecreasing and nonnegative, with an absolutely continuous representative on almost every characteristic. Both gain forcing and collision frequency are integrable along such characteristics by Lemma~\ref{loc3:lem:char} and \eqref{loc3:eq:L}. No smallness restriction depends on the auxiliary data norm.

\subsection{Kaniel--Shinbrot iteration and existence}
Write $D_t=\partial_t+v\cdot\nabla_x$. Set $h_1=0$, $g_1=f^+$, and recursively solve
\begin{align*}
 D_tg_{n+1}+g_{n+1}L(h_n)&=\Qp(g_n,g_n),\\
 D_th_{n+1}+h_{n+1}L(g_n)&=\Qp(h_n,h_n),\qquad
 g_{n+1}(0)=h_{n+1}(0)=f_0.
\end{align*}
 All linear equations are understood via integrating factors along characteristics. In particular $g_2=g_1$ and $h_2^\#=f_0\exp(-\int_0^t L(g_1)^\#)$, where $H^\#(t)=U(-t)H(t)$. By \eqref{loc3:eq:L}, $L(g_1)\in L^{q_{\ell}}_tL^{r_{\ell}}_xL^Z_v$; hence the exponent is finite almost everywhere on $I_T$, by the shear and Fubini argument. The gain sources are bounded by $\Qp(g_1,g_1)$, also integrable along characteristics. The beginning condition is $0=h_1\leq h_2\leq U(t)f_0\leq g_2=g_1$.

The integrating factor formula for nonnegative source and damping is monotone increasing in the source and decreasing in the damping. Inductively it gives
\[
 0\leq h_n\leq h_{n+1}\leq g_{n+1}\leq g_n\leq g_1.
\]
 Indeed $h_n$ increasing makes the source of $h_{n+1}$ increase, and $g_n$ decreasing makes its damping decrease; the reverse holds for $g_{n+1}$, and comparison of source and damping yields $h_{n+1}\leq g_{n+1}$. Thus the pointwise limits $h\leq g$ belong to $X_s\cap X_{\ell}$. Dominated convergence in the collision integrals and the integrating factor formulas is justified by $\Qp(g_1,g_1)$ and $L(g_1)$ along characteristics; the underlying velocity integrals are finite almost everywhere by \eqref{loc3:eq:B1} and \eqref{loc3:eq:L}. The transfer of almost everywhere convergence to the postcollisional velocities follows from the fixed-$\omega$ reflection and Fubini argument of Subsection~\ref{iteration-section}. Equivalently the limiting equations hold in $L^{m_*}$ by \eqref{loc3:eq:B2} and Lemma~\ref{loc3:lem:char}:
\[
 D_tg+gL(h)=\Qp(g,g),\qquad D_th+hL(g)=\Qp(h,h),\qquad g(0)=h(0)=f_0.
\]
 Set $w=g-h\geq0$. Subtraction gives
\[
 D_tw+wL(g)=\Qp(g,w)+\Qp(w,h)+\Qm(g,w),\quad w(0)=0.
\]
 Dropping the damping yields $0\leq w\leq W[\Qp(g,w)+\Qp(w,h)+\Qm(g,w)]$. By \eqref{loc3:eq:B2} and Strichartz,
\[
 \norm{w}_{X_{\ell}}\leq CT^{(-1-\gamma)/2}(\norm{g}_{X_s}+\norm{h}_{X_s})\norm{w}_{X_{\ell}}
 \leq 2CT^{(-1-\gamma)/2}\norm{f^+}_{X_s}\norm{w}_{X_{\ell}}.
\]
 Reducing $c$ once more, the coefficient is less than one. Thus $w=0$, and the common limit $f$ solves the full equation with $0\leq f\leq f^+$. Both collision terms lie in $Y_{\ell,s}$ and \eqref{loc3:eq:mild} holds by Lemma~\ref{loc3:lem:char}. This proves $C(I_T;L^{m_*})$ continuity and \eqref{loc3:eq:bound2}. The characteristic profile is absolutely continuous almost everywhere. Since
\[
 0\leq f^\#(t)\leq (f^+)^\#(t)\leq (f^+)^\#(T)\in L^{a_s},
\]
 dominated convergence gives $f^\#\in C(I_T;L^{a_s})$; strong continuity of $U(t)$ gives the corresponding assertion for $f$. The principal estimates follow by domination, \eqref{loc3:eq:majorant} and \eqref{loc3:eq:interp}.

\subsection{Uniqueness and continuous dependence}
Let $g,h$ be nonnegative mild solutions in the asserted uniqueness class. For $w=g-h$, the correct difference equation is
\[
 D_tw+wL(g)=\Qp(g,w)+\Qp(w,h)-\Qm(h,w),\qquad w(0)=g_0-h_0.
\]
 All terms are integrable along characteristics by \eqref{loc3:eq:B2} and \eqref{loc3:eq:L}. The integrating factor is bounded by one. Hence on $I=[t_0,t_1]$,
\[
 |w(t)|\leq U(t-t_0)|w(t_0)|+W_{t_0}\big[\Qp(g,|w|)+\Qp(|w|,h)+\Qm(h,|w|)\big](t).
\]
 Using both the energy and the mixed norm estimates yields
\begin{equation}\label{loc3:eq:diff}
 \norm{w}_{E_{\ell}(I)}\leq C\norm{w(t_0)}_{L^{m_*}}
 +C|I|^{(-1-\gamma)/2}(\norm{g}_{X_s(I)}+\norm{h}_{X_s(I)})\norm{w}_{X_{\ell}(I)}.
\end{equation}
 By subdividing $I_T$ into finitely many short intervals the coefficient becomes less than $1/2$, establishing uniqueness with common data for all finite norms in this class. For the constructed solutions on the common lifespan corresponding to $M_0$, their principal bounds and the choice of $c$ allow absorption on all of $I_T$, giving \eqref{loc3:eq:lip} with constant independent of the size of the auxiliary norms.

For continuity in the principal energy space, suppose $f_{0,n}\to f_0$ in $L^{a_s}\cap L^{m_*}$ with principal norms at most $M_0$. Denote the corresponding solutions and gain-only majorants by $f_n$ and $f_n^+$. Then $f_n^+\to f^+$ in $C(I_T;L^{a_s})\cap X_s$ by the gain-only difference estimate. Write $V_n=(f_n^+)^\#(T)$, $V=(f^+)^\#(T)$, so $V_n\to V$ in $L^{a_s}$. For any sequence $t_n\in I_T$,
\[
 v_n=|f_n^\#(t_n)-f^\#(t_n)|\leq V_n+V,\qquad
 \norm{v_n}_{L^{m_*}}\longrightarrow0
\]
 by \eqref{loc3:eq:lip}. The truncated functions $k_n=\min(v_n,2V)$ converge to zero in measure and are bounded by $2V$. Dominated convergence along subsequences gives $\norm{k_n}_{L^{a_s}}\to0$, and $0\leq v_n-k_n\leq|V_n-V|$. Hence $\norm{v_n}_{L^{a_s}}\to0$ for every $t_n$, proving uniform convergence in time. Likewise $|f_n-f|\leq f_n^++f^+$ and $f_n-f\to0$ in $X_{\ell}$. Truncate by $2f^+$ and apply dominated convergence in the finite-exponent mixed norm $X_s$ along almost-everywhere convergent subsequences; the remainder is bounded by $|f_n^+-f^+|$ in $X_s$. This proves continuity in $X_s$.

This completes the proof of Theorem~\ref{main-local}. We do not claim a Lipschitz estimate in the principal norm measured solely by the principal data norm, or uniqueness in the principal space alone.

\subsection{Relation to the 2017 and 2023 papers}\label{loc3:sec:corrections}
This theorem is a correction and a three-dimensional reformulation of the approach of Theorem 1.2 in \cite{HJ23}, which uses the gain-only result of Theorem 1.3 in \cite{HJ17}. The following are the principal changes.

\paragraph{Angular assumption.} Proposition 2.3 of both papers invokes a gain inequality under the integrable cutoff alone. That assumption does not suffice for the general exponents claimed there; see the counterexamples in Remark~\ref{angular-cutoff-rem}. The weighted condition in Proposition~\ref{P:Convolution} is a sufficient replacement. Our bounded angular kernel $b(\cos\theta)$, expressed in the reflection parametrization, satisfies this condition for every gain estimate used here. The loss bound requires no stronger angular assumption.

\paragraph{Principal Strichartz exponents.}
The interval in (1.7) of \cite{HJ17}, Theorem 1.3, and (1.10) of \cite{HJ23}, Theorem 1.2, is $1/2<\alpha<2/3$. The exact direct range is \eqref{loc3:eq:direct-range}. Thus for $-3<\gamma\leq-3/2$ no part of the open interval is lost by principal dual admissibility, whereas for $-3/2<\gamma<-1$ the subinterval
\[
 1/2<\alpha\leq5/6-1/[2(3+\gamma)]
\]
is not covered by the two nonendpoint homogeneous estimates. The equality case is the failed homogeneous endpoint; strict violation lies beyond admissibility. For example, $\gamma=-6/5$, $\alpha=8/15$ gives $1/\widetilde q_s=39/50>7/10=1/a_s'$. The full equation proof of the 2017 paper also improperly uses its loss estimate for equal principal inputs: $1/p_s>1/\widetilde p_s'$, the reverse of the required inequality. The 2023 paper recognized that loss issue, but retained the unchecked principal dual range. Our higher-triple construction and interpolation recover every original principal output triple, and the redesigned auxiliary mixed bounds prove uniqueness even when the target principal dual is inadmissible.

\paragraph{Auxiliary Strichartz exponents.}
Section 3.4 (p.~17) of \cite{HJ23} proposes
\[
 1/p_2=\frac{2\alpha k}{3},\quad 1/r_2=\frac{(3\alpha-1)k}{3},\quad
 1/\widetilde p_2'=\frac{(3\alpha-1)k}{3},\quad 1/\widetilde r_2'=\frac{2\alpha k}{3}.
\]
The output harmonic mean is $m_{\rm HJ}$ with reciprocal $(5\alpha-1)k/6$. The time reciprocals coincide, $1/q_2=1/\widetilde q_2=(1-\alpha)k/2$. The output condition holds exactly when $\alpha>1/2$; the dual condition holds exactly when $k(1+\alpha)<3$, i.e. $\alpha<3/k-1$. All spatial and velocity exponents are in $(1,\infty)$ in dimension three. Therefore, with the bounded angular assumption, the original two pairs of triples both pass the nonendpoint checks precisely on
\begin{equation}\label{loc3:eq:HJ-range}
 \max\{1/2,5/6-1/(2k)\}<\alpha<\min\{2/3,3/k-1\}.
\end{equation}
The auxiliary upper bound is restrictive for $\gamma>-6/5$ and the intersection is empty for $\gamma\geq-12/11$. For example, $\gamma=-21/20$, $\alpha=3/5$ gives $1/\widetilde q_2=39/100>7/20=1/m_{\rm HJ}'$. These are failures of the published exponent checks, not counterexamples to local existence. Equations \eqref{loc3:eq:aux-gap}--\eqref{loc3:eq:dual-aux} remove the obstruction.

\paragraph{Data and conclusions.}
For every original $\alpha$, the old two data assumptions imply the new ones by the interpolation remark. We assert uniqueness in $X_s\cap E_{\ell}$, auxiliary Lipschitz stability, and principal continuity with the intersection data norm, not a principal Lipschitz estimate measured solely by the principal data norm. The characteristic lemma, propagation on Picard iterates, correct sign of the difference of two full solutions, and dominated convergence fill in the steps of Sections 3.1--3.4 of \cite{HJ23}.


\noindent{\bf Data availability:} No data were used for the research described in the article.

\noindent{\bf Conflict of interest:} The authors declare no conflicts of interest.

\noindent{\bf Declaration on the use of AI tools.} ChatGPT was used to assist with drafting and revising parts of the manuscript, checking mathematical arguments, and editing the English. The authors take responsibility for the final mathematical arguments and the contents of the manuscript.

\noindent{\bf Acknowledgments.}
The research of C.-Y. Chou was supported by NSTC 115-2115-M-007-014-MY3.
The research of L.-B. He was supported by NSF of China under Grant No. 11771236 and 
New Cornerstone Investigator Program 100001127.
The research of J.-C. Jiang was supported in part by  
NSTC 115-2115-M-007-014-MY3 and NSTC 116-2124-M-002-013.
D. Spector was supported by NSTC 113-2115-M-003-017-MY3.

\end{document}